\documentclass[12pt]{article}

\newcommand{\RED}[1]{{\color{red}{#1}}}

\usepackage{amssymb}
\usepackage{amsfonts}
\usepackage{latexsym}
\usepackage{graphicx}

\usepackage[usenames]{color}
\usepackage{amsmath,amsthm}

\usepackage{color}

\newcommand{\fk}{\mathfrak{k}}
\newcommand{\fA}{\mathfrak{A}}

\newcommand{\fX}{\mathfrak{X}}
\newcommand{\fY}{\mathfrak{Y}}
\newcommand{\fF}{\mathfrak{F}}

\newcommand{\qn}{\mathrm{q}\max\mbox{-}\lhd}

\newcommand{\qa}{\mathrm{q}\min\mbox{-}\lhd}

\newcommand{\QQQ}{\mbox{\footnotesize \rm Q}}
\newcommand{\EEE}{\mbox{\footnotesize \rm E}}
\newcommand{\PPP}{\mbox{\footnotesize \rm P}}
\newcommand{\HHH}{\mbox{\footnotesize \rm H}}
\newcommand{\LLL}{\mbox{\footnotesize \rm L}}

\newcommand{\ignore}[1]{}

\newcommand{\sn}{\mathrm{sn}}

\newcommand{\beqn}{\begin{eqnarray*}}
\newcommand{\eeqn}{\end{eqnarray*}}

\newcommand{\aut}{\mathrm{aut}}

\newcommand{\soc}{\mathrm{soc}}

\newcommand{\Z}{\mathbb{Z}}

\newcommand{\A}{\mathbb{A}}
\newcommand{\C}{\mathbb{C}}

\newcommand{\N}{\mathbb{N}}
\newcommand{\Q}{\mathbb{Q}}
\newcommand{\ES}{\mathbb{S}}

\newcommand{\Matrix}[1]{\ensuremath{\left[\begin{array}%
{cccccccccccccccccccccccc} #1 \end{array}\right]}}

\renewcommand{\AA}{{\mathcal A}} 

\newcommand{\CC}{{\mathcal C}}

\newcommand{\MM}{{\mathcal M}}

\newcommand{\PP}{{\mathcal P}}

\newcommand{\LL}{{\mathcal L}}

\newtheorem{theorem}{Theorem}[section]
\newtheorem{lemma}[theorem]{Lemma}
\newtheorem{definition}[theorem]{Definition}
\newtheorem{corollary}[theorem]{Corollary}
\newtheorem{proposition}[theorem]{Proposition}
\newtheorem{remark}[theorem]{Remark}
\newtheorem{remarks}[theorem]{Remarks}
\newtheorem{example}[theorem]{Example}

\renewcommand{\epsilon}{\varepsilon}
\newcommand{\ONE}{{\bf 1}}

{\begingroup

  \begin{enumerate}}
  {\end{enumerate}\endgroup}

\newcommand{\END}{\hfill\mbox{\raggedright$\Diamond$}}

\title{Quasi-Noetherian and Quasi-Artinian Groups}

\author{Falih A.M. Aldosray\\
        Department of Mathematics\\
	Umm Al-Qura University\\
	PO Box 56199 \\ 
	Makkah, Saudi Arabia 
               \and
        Ian Stewart \\
        Mathematics Institute \\
        University of Warwick \\
        Coventry CV4 7AL \\
        United Kingdom
}

\begin{document}

\maketitle

\begin{abstract}

We investigate various chain conditions in
groups; in particular, quasi-Noether\-ian and quasi-Artinian
groups. These notions generalise the usual Noetherian and Artinian conditions 
for normal subgroups, and some results are analogous to known theorems about
rings and Lie algebras. We establish basic closure properties,
study the Fitting and soluble radical, and discuss prime and semiprime 
normal subgroups. We prove that the radical is the intersection of finitely
many prime normal subgroups in both quasi-Noetherian and quasi-Artinian
groups; that any soluble extension of a Noetherian group is 
quasi-Noetherian, with a similar result for quasi-Artinian groups;
and that any normal subgroup of finite index in a
quasi-Noetherian (respectively quasi-Artinian) group is quasi-Noetherian (respectively quasi-Artinian), analogues of theorems of Wilson for Noetherian and Artinian 
groups. We give two examples to show that
the natural analogues of these theorems for Lie algebras are false.
Finally, we prove that for {\em FC}-groups the conditions
quasi-Noetherian, quasi-Artinian, soluble-by-finite, and finite-by-soluble
are equivalent.

\end{abstract}

\section{Introduction}

Chain conditions in algebra were introduced by Noether \cite{N20} 
in the context of ring theory and invariant theory, and were further developed by Artin \cite{A27}. The adjectives
`Noetherian' and `Artinian' are commonly used to indicate ascending,
respectively descending, chain conditions (ACC/DCC). The terms `maximal condition' and
`minimal condition' are also common. Analogous conditions in groups
go back at least to Kuro\v{s} \cite{K55}, mainly in the context of generalised soluble 
and generalised nilpotent groups. Significant advances in that area were made by Hall \cite{pH88},
Bryant \cite{B79},
Hartley and collaborators \cite{BH79,H68,H77,HP76}, Robinson \cite{R68,R72a}, and others. Analogous concepts for Lie
algebras have also been studied \cite{AS74}. The interplay between rings, groups, and
Lie algebras has proved fruitful, but is too extensive to summarise here.

Recently, more general notions of quasi-Noetherian and quasi-Artinian
structures, originating in ring theory, have been defined and studied
for Lie algebras \cite{A83,AS19,AS21,AS24,KH84} and groups \cite{S85}.
Beachy \cite{B71} has studied quasi-Artinian rings.
 Some results translate directly between these areas, with very similar proofs. More interesting are
those that remain true but require different proofs, or become false
in the new context. Another source of motivation is the `duality'
between Noetherian and Artinian conditions. Indeed, these conditions are
sometimes closely related. In particular the Akizuki--Hopkins--Levitzki theorem \cite{A35,H39,L40}
states that every left Artinian ring is left Noetherian. 

Here we record a number of results concerning or related to
quasi-Noetherian and quasi-Artinian groups. 
We also show that  theorems of Wilson \cite{W70} on subgroups 
of finite index in Noetherian or Artinian groups do not have
valid Lie algebra analogues.

\subsection{Outline of Paper}

General notation and terminology are discussed in Section \ref{S:NT},
which also collects basic results that are required later. The main topics
are group commutators and associated structures, and lattices, especially
modular lattices.

Section \ref{S:GCCG} introduces generalisations of the Noetherian and Artinian
chain conditions for normal subgroups, leading to the definitions
of quasi-Noetherian and quasi-Artinian groups. The latter
have been studied previously by Sakamoto \cite{S85}.
Both classes contain all soluble groups;
any Noetherian group (maximal condition for normal subgroups) is
quasi-Noetherian; any Artinian group (minimal condition for normal subgroups) is
quasi-Artinian.
We discuss possible alternative
definitions, which turn out to be less general. We establish basic properties of
these two classes of groups. In particular, they are closed under quotients and finite
direct products. However, they are not closed under extensions: Example \ref{ex:q_max_not_E}
constructs an abelian-by-simple group that is not quasi-Noetherian. Sakamoto \cite[Example 5.1]{S85} shows that the class of quasi-Artinian groups is not
closed under extensions. We prove that a quasi-Noetherian extension
of a Noetherian group is quasi-Noetherian, with an analogous Artinian result.
We also show that a group is quasi-Noetherian if and only if it is quasi-Noetherian
modulo its centre, again with an analogous Artinian result.

Section \ref{S:R} recalls the definitions of three radicals of groups:
the Fitting radical, the soluble
radical, and the intersection of all minimal prime 
normal subgroups. We investigate
their properties for quasi-Noetherian and quasi-Artinian groups.
In both cases the soluble radical is a soluble group. Following Kurata \cite{K64}
we define prime and semiprime normal subgroups. We prove that
the soluble radical is contained in the radical. The main theorem is that
the radical of a quasi-Artinian group is the intersection of finitely
many prime normal subgroups. 

Section \ref{S:NSFI} develops (partial) analogues of two theorems of
Wilson \cite{W70}: any subgroup of finite index of a Noetherian 
(Artinian) group is Noetherian (Artinian). We prove analogous results
for quasi-Noetherian and quasi-Artinian groups, with the additional
hypothesis that the finite index subgroup is normal (generalising to subnormal).
The proofs were found using Artificial Intelligence (GPT 6.1S0l), and 
rely on a theorem of Fisher \cite{F79} about modular lattices.
We discuss Lie algebra analogues of Wilson's theorems, 
and construct examples showing that an ideal
of finite codimension in a Noetherian (hence also quasi-Noetherian)
Lie algebra need not be quasi-Noetherian (hence not Noetherian), 
with a similar result for quasi-Artinian/Artinian Lie algebras.

Section \ref{S:RNAC} concerns 
relations between the Noetherian and Artinian conditions
for normal subgroups and the quasi-Noetherian and 
quasi-Artinian conditions. We show that
a semisimple quasi-Noetherian group need not be Noetherian,
and give an example of
a semisimple locally finite group that is quasi-Artinian 
and quasi-Noetherian, but not Artinian 
or Noetherian.

Section \ref{S:FC} studies the quasi-Noetherian and 
quasi-Artinian conditions in
$FC$-groups: groups in which every conjugacy class is finite.
In particular we show that these conditions are equivalent for $FC$-groups, and both
are equivalent to the group being finite-by-soluble, which for $FC$-groups
is equivalent to being soluble-by-finite.

\subsection{Notation and Terminology}
\label{S:NT}

Our notation and terminology for groups is standard, except
for new concepts introduced in the paper. For clarity, we
briefly recall some of the basics. Additional notation is explained when required.

If $x, y \in G$ then the {\em conjugate} of $x$ by $y$ is written
\[
x^y = y^{-1}xy
\]
The {\em commutator} of $x$ and $y$ is
\[
[x,y] = x^{-1}y^{-1}xy = x^{-1}x^y
\]
We denote the identity element of a group by $1$ unless otherwise stated,
and the one-element group is denoted by ${\bf 1}$.
We write $H \lhd G$ if $H$ is a normal subgroup of $G$.

The subgroup generated by $X \subseteq G$ is $\langle X \rangle$.
The normal closure of $X \subseteq G$ (smallest normal subgroup
containing $X$) is $\langle X \rangle^G$. The core of a subgroup $H$
(smallest normal subgroup contained in $H$) is denoted by ${\rm core}_G(H)$.

If $X, Y \subseteq G$ then their {\em commutator subgroup} is
\[
[X,Y] = \langle [x,y] : x\in X, y \in Y \rangle
\] 
The {\em derived group} of $G$ is
\[
G' = \langle [x,y] : x,y \in G \rangle
\]
and the {\em derived series} comprises the subgroups $G^{(m)}$
defined inductively by 
\[
G^{(0)} = G \qquad G^{(n+1)}=(G^{(n)})'
\]
so $G'=G^{(1)}$. The group $G$ is {\em soluble} of {\em derived length} $n$ 
if $G^{(n)}=\ONE$ for some finite $n$. By induction,
\begin{equation}
\label{L:obvious}
(G^{(m)})^{(n)} = G^{(m+n)}
\end{equation}

The {\em centraliser} of a subgroup $H \subseteq G$ is
\[
C_G(H) = \{ x \in G : xh = hx\ \ \forall h \in H \} = \{ x \in G : [x,H] = \ONE \}
\]
The {\em centre} of $G$ is $C_G(G)$, denoted $\zeta_1(G)$, and the
{\em upper central series} comprises the subgroups $\zeta_m(G)$
defined inductively by
\[
\zeta_{m+1}(G)/\zeta_m(G) = \zeta_1(G/\zeta_m(G))
\]
The {\em lower central series} comprises the subgroups $\gamma_m(G)$,
where $\gamma_1(G) = G'$ and
\[
\gamma_{m+1}(G) = [G,\gamma_m(G)]
\]
The group $G$ is {\em nilpotent} of {\em class} $m$ if $\zeta_m(G)=G$ for some finite $m$.
Equivalently, $\gamma_m(G)=\ONE$. A group is nilpotent of class 1 if and only if it is abelian.

The following lemma, which is well known, goes back 
at least to Fitting \cite{F38}. 
\begin{lemma}
\label{L:comm_prod}
Let $H,K,X$ be normal subgroups of $G$. Then 
\[
[HK,X] =\langle [H,X],[K,X]\rangle = [H,X][K,X]
\]
\end{lemma}
\begin{proof}
See \cite[p.49]{R72a}.
\end{proof}
There are easy generalisations obtained by applying this result inductively;
again see \cite[p.49]{R72a}.
For example $[HK,XY] = [H,X][K,X][H,Y][K,Y]$. This is the group analogue
of bilinearity of the Lie algebra commutator.

Multiple commutators are left-normed; in particular $[x,y,z]=[[x,y],z]$ and
$[X,Y,Z] = [[X,Y],Z]$.
In this notation, another useful property is:
\begin{lemma}[\bf Three Subgroups Lemma]
\label{L:TSL}
Suppose that $X,Y,Z$ are subgroups of a group $G$ and
$N \lhd G$. Then $[X,Y,Z]\subseteq N$ and $[Y,Z,X]\subseteq N$ imply that
$[Z,X,Y]\subseteq N$. 
\end{lemma}

\begin{proof}
This follows from the Hall-Witt identity:
\begin{equation}
\label{E:H-W}
[x,y^{-1},z]^y [y,z^{-1},x]^z [z,x^{-1},y]^x = 1
\end{equation}
See for example Isaacs \cite[Corollary 8.28]{I93}.
\end{proof}

\begin{remark}\em
The Three Subgroups Lemma
is proved in Witt \cite[Satz 7]{W37} in the case $N = \ONE$, which immediately
implies the more general version of Lemma \ref{L:TSL}. 
The Hall-Witt identity \eqref{E:H-W} 
is usually viewed as a group-theoretic analogue of the
Jacobi identity in Lie algebras. Its history is complicated and obscure,
and its attribution to either Hall or Witt rests on `folklore'.
It is often attributed to Hall \cite{pH34} or Witt \cite{W37}, but neither 
publication contains \eqref{E:H-W} or a trivial variant of it. Hall \cite[Section 2]{pH34}
has some related formulas; Witt \cite[Section 4]{W37} contains
several similar commutator identities, most of them more complicated.
Hall included it in his duplicated Edmonton Notes \cite{pH57}, later published in Hall \cite[pp. 417--462, Lemma 3.1]{pH88}.
Macdonald and Neumann \cite[Section 1]{MN88} state that as far as they could determine,
\eqref{E:H-W} is due neither to Hall nor Witt. 
Anecdotal evidence suggests that \eqref{E:H-W}
was probably found by Hall some time between 1937 and 1950, but not published.
See MathOverflow \cite{MO23} for further information.
\end{remark}
 
Lemma \ref{L:TSL} implies the following well known result.

\begin{lemma}
\label{L:3SL}
If $X,Y,N \lhd G$ and $[X,Y,Y]\subseteq N$ then $[X,Y'] = [X,[Y,Y]] \subseteq N$.
\end{lemma}
\begin{proof}
Apply the Three Subgroups Lemma \ref{L:TSL}.
\end{proof}

We use a minor variant of the standard notation for
group classes and closure operations
introduced by Hall~\cite{pH59,pH63}, described in detail in
Robinson~\cite[Section 1.1]{R72a} and the Index of Notation on pages XII--XIV
of that book. The main differences are that we write closure operations
as small Roman capitals, such as $\EEE$, instead of bold italic \textbf{\textit{E}}.
Also we use $\EEE$, not $\PPP$ or \textbf{\textit{P}}, for closure under extensions, and
$\QQQ$, not $\HHH$ or \textbf{\textit{H}}, for closure under quotients.
Specifically, if $\fX$ is a class of groups then:

\qquad  $\QQQ\fX$ consists of
all quotients (homorphic images) of groups in $\fX$.

\qquad   $\EEE\fX$ consists of all groups $G$ having a finite series of subgroups
 \[
 \ONE =  G_1 \lhd G_2 \lhd \cdots \lhd G_n
 \]
\qquad\qquad\ such that $G_{i+1}/G_i \in \fX$ for $1\leq i \leq n-1$.

\qquad  $\LLL\fX$ consists of all groups in which every finite subset generates a group in $\fX$.

If $\fX, \fY$ are classes of groups, then $\fX\fY$ denotes the class of all groups
$G$ with a normal subgroup $N \lhd G$ such that $N \in\fX$ and $G/N \in \fY$. 
We call such groups $\fX$-{\em by}-$\fY$ groups. We use the following notations
for standard classes:

\qquad $\fF$ : finite groups.

\qquad$\fA$ : abelian groups.

\qquad$\EEE\fA$ : soluble groups.

\qquad$\LLL\EEE\fA$ : locally soluble groups.

\qquad$\LLL\fF$ : locally finite groups.

\qquad $\max$ : groups with the maximal condition for subgroups.

\qquad $\min$ : groups with the minimal condition for subgroups.

\qquad $\max-\lhd$ : groups with the maximal condition for normal subgroups.

\qquad $\min-\lhd$ : groups with the minimal condition for normal subgroups.

\subsection{Lattices}

We review some basic concepts from lattice theory for use in Section \ref{S:NSFI};
see Birkhoff \cite{B67} or Cohn \cite{C65}.
Let $\LL$ be a lattice, with partial order $\leq$, meet operation $\wedge$,
and join $\vee$. We say $\LL$ is {\em modular} if
\[
a \leq b\ \Rightarrow\ a \vee(b \wedge c) = (a \vee c)\wedge b \qquad \mbox {for all}\ a,b,c, \in \MM
\]
Equivalently, $\LL$ satisfies the {\em modular identity} 
\[
(a\wedge b)\vee(c \wedge b) = ((a\wedge b)\vee c)\wedge b
\]
for example, it is well known that the set of normal subgroups of a group, ordered
by containment, is modular, with
\[
A \vee B = AB \qquad A \wedge B = A \cap B
\]
for normal subgroups $A,B$.

A {\em lattice congruence} on a lattice $\LL$ is an equivalence relation $\sim$
on $\LL$ that is compatible with the meet and join. That is, if $a \sim a'$ and $b \sim b'$
then $a' \wedge b' \sim a \wedge b$ and  $a' \vee b' \sim a \vee b$. The
equivalence classes then form a {\em quotient lattice} $\LL/\!\! \sim$ with meet and join
induced from $\LL$. Equivalently, a {\em lattice homomorphism} is a
map $\phi: \LL \to \MM$, for a lattice $\MM$, such that 
\[
\phi(a \wedge b) = \phi(a) \wedge \phi(b) \qquad \phi(a \vee b) = \phi(a) \vee \phi(b)
\]
This induces the equivalence relation $\sim$ such that
\[
a \sim b \iff \phi(a) = \phi(b)
\]

\begin{lemma}
\label{L:modular_quot}
A quotient lattice of a modular lattice is modular.
\end{lemma}
\begin{proof}
This follows trivially from the modular identity.
\end{proof}

\section{Generalised Chain Conditions for Groups}
\label{S:GCCG}

We now define  generalisations of the Noetherian and Artinian
chain conditions for normal subgroups,
in the context of (infinite) group theory.

\subsection{Quasi-Noetherian Groups}

Quasi-Noetherian Lie algebras were introduced in \cite{A83}.
The analogous concept for groups is defined in the obvious manner:

\begin{definition}\em
\label{D:qmax}
A group $G$ is {\em quasi-Noetherian} if, for every 
ascending chain $N_1 \subseteq N_2 \subseteq \cdots$ of normal subgroups
of $G$, there exists $m \geq 1$ such that
\begin{equation}
\label{E:qN}
[G^{(m)}, N_\infty] \subseteq N_m \quad \mbox{where}\quad N_\infty =\   \bigcup_n N_n
\end{equation}
The class of quasi-Artinian groups is denoted by $\qn$.
\qed\end{definition}

Clearly every soluble or Noetherian group is quasi-Noetherian.

\begin{remark}\rm
This definition is equivalent to the usual one in the literature, which states that
under the same conditions there exists $m$ such that 
\begin{equation}
\label{E:qNv}
[G^{(m)},N_n] \subseteq N_m \quad \mbox{for all}\ n \geq 1
\end{equation}
Clearly \eqref{E:qN} implies \eqref{E:qNv}. For the converse,
assume \eqref{E:qNv}. If $g \in [G^{(m)}, N_\infty]$ then $g = [g_1,h_1] \cdots [g_k,h_k]$,
where each $g_i \in G^{(m)}$ and $h_i \in N_{n(i)}$ for some $n(i)$. Let
$r = \max{n(i)}$. Then $g \in [G^{(m)}, N_r]$. If $s = \max{m,r}$ then
$g \in [G^{(s)}, N_s]$.  Therefore $[G^{(s)}, N_\infty] \subseteq  \bigcup_i [G^{(s)}, N_i] \subseteq N_s$. This is \eqref{E:qN} with $m$ replaced by $s$.
\end{remark}

\subsection{Quasi-Artinian Groups}

Quasi-Artinan groups are in a sense `dual' to  quasi-Noetherian ones,
and have been studied previously. (However, see `Alternative Definitions' below.)
Quasi-Artinian Lie algebras were introduced in \cite{A83},
which also mentions the natural group-theoretic analogue.
Kubo and Honda \cite{KH84} answered a question left open in \cite{A83},
showing that a semisimple quasi-Artinian Lie algebra need not be Artinian.
Sakamoto \cite{S85} showed that a semisimple quasi-Artinian group
 need not be Artinian. 
 
 \begin{definition}\em
\label{D:qmin}
A group $G$ is {\em quasi-Artinian} if, for every 
descending chain $N_1 \supseteq N_2 \supseteq \cdots$ of normal subgroups
of $G$, there exists $m \geq 1$ such that
\begin{equation}
\label{E:qA}
[G^{(m)}, N_m] \subseteq N_\infty    \quad \mbox{where}\quad N_\infty =\bigcap_n N_n 
\end{equation}
The class of quasi-Artinian groups is denoted by $\qa$.
\qed\end{definition}

Clearly every soluble or Artinian group is quasi-Artinian.

\begin{remark}\rm
This definition is equivalent to the usual one in the literature, which states that
under the same conditions there exists $m$ such that 
\begin{equation}
\label{E:qAv}
[G^{(m)},N_m] \subseteq N_n \quad \mbox{for all}\ n \geq 1
\end{equation}
Clearly \eqref{E:qA} implies \eqref{E:qAv}. 
Equally clearly, \eqref{E:qAv} implies \eqref{E:qA}.
\end{remark}

%%%%%%%%%%%%%%

\subsection{Alternative Definitions}

At first sight there are two reasonable ways to define `dual' notions here. 
An alternative quasi-Noetherian condition is
\begin{equation}
\label{E:qN2}
[G^{(m)}, N_m] \supseteq N_\infty  \quad \mbox{where}\quad N_\infty =\bigcup_{n\in\N} N_n 
\end{equation}
An alternative quasi-Artinian condition is
\begin{equation}
\label{E:qA2}
[G^{(m)}, N_\infty] \supseteq N_m   \quad \mbox{where}\quad N_\infty =\bigcap_{n\in\N} N_n 
\end{equation}

The analogues of definitions \eqref{E:qN} and \eqref{E:qA} are standard in the  literature for
Lie algebras, and \eqref{E:qA} is used for quasi-Artinian groups in Sakamoto \cite{S85}, so we have adopted them here. This choice exchanges the roles of $N_m$ and $N_\infty$ but keeps
the containment relation $\subseteq$ the same in both cases. The alternative
definitions preserve the roles of $N_m$ and $N_\infty$ but reverse
the containment relation to $\supseteq$.

It might seem that a more natural duality would avoid swapping  $N_m$ and $N_\infty$, making
\eqref{E:qA2} dual to \eqref{E:qN} and \eqref{E:qA} dual to \eqref{E:qN2}.
Either choice generalises the corresponding Noetherian or
Artinian condition, because in those cases $N_\infty = N_m$ for some $m$
and the containment relations become equality. 
However, conditions \eqref{E:qN} and \eqref{E:qA} are more general
than the alternatives, which provides further justification for the choices made in the
existing literature. Specifically:

\begin{lemma}
\label{L:newQN}
{\rm (a)}
Condition \eqref{E:qN2} implies condition \eqref{E:qN}. That is, every `alternative' 
 quasi-Noetherian group is quasi-Noetherian.
 
{\rm (b)}
Condition \eqref{E:qA2} implies condition \eqref{E:qA}. That is, every `alternative' 
 quasi-Artinian group is quasi-Artinian. 
 
 {\rm (c)}  Condition \eqref{E:qN2} is not equivalent to \eqref{E:qN},
and \eqref{E:qA2} is not equivalent to \eqref{E:qA}.
\end{lemma}
\begin{proof}

(a)
Assume \eqref{E:qN2}; that is, $[G^{(m)}, N_m] \supseteq N_\infty$. Then
\[
[G^{(m)}, N_\infty] \subseteq [G^{(m)}, [G^{(m)}, N_m]] \subseteq N_m
\]
since $N_m \lhd G$. This is condition \eqref{E:qN}.

(b) Assume \eqref{E:qA2}; that is, $[G^{(m)}, N_\infty] \supseteq N_m$. Then
\[
[G^{(m)}, N_m] \subseteq [G^{(m)}, [G^{(m)}, N_\infty]] \subseteq N_\infty
\]
since $N_m \lhd G$. This is condition \eqref{E:qA}.

(c) In each case let
$G$ be any nontrivial abelian group, and take $N_i = G$ for all $i$.
Then $G$ is both quasi-Noetherian and quasi-Artinian, but conditions
\eqref{E:qN2} and \eqref{E:qA2} fail.
\end{proof}

\subsection{Basic Properties}

Several basic properties of groups in these two classes are proved
in \cite{A83,S85}. The following result is analogous to \cite[Theorem 3.1(iii)]{A83}.

\begin{theorem}
\label{T:QN1.1}
Let $G$ be a group.  Then the following are equivalent:

\noindent{\rm (a)} $G \in \qn$.

\noindent{\rm (b)} For any non-empty collection $\CC$ of normal subgroups of $G$,
there exists $N \in \CC$ and $m \in \N$ such that $[G^{(m)},J] \subseteq N$
for any $J \in \CC$ with $N \subseteq J$.
\end{theorem}
\begin{proof}

(a) $\Rightarrow$ (b): Suppose that (b) does not hold for some $\CC$. 
Then for any $m$ we can find successively $N_n \in \CC$ such that $N_n \subseteq N_{n+1}$
but $[G^{(m)}, N_{n+1} ] \not\subseteq N_n$. In particular, 
$[G^{(m)},N_{m+1}] \not\subseteq N_{m+1}$. Therefore
$[G^{(m)},\bigcup_n N_n] \not\subseteq N_m$. Since $m$ is arbitrary, (a) does not hold.

(b) $\Rightarrow$ (a): this is clear.
\end{proof}

A dual result along similar lines holds for quasi-Artinian groups.
This is equivalent to \cite[Lemma 1.1]{S85} and we do not state or prove it here.

\begin{proposition}
\label{P:QN1.2}
Suppose that $N \lhd G$, $G/N$ is soluble, and the set of normal subgroups
\[
\{[K,N] : K \lhd G\}
\]
 has a maximal element. Then $G \in \qn$.
\end{proposition}
\begin{proof}
Let $K_1 \subseteq K_2 \subseteq \cdots$ be an ascending chain
of normal subgroups of $G$ with $\bigcup_n K_n = K_\infty$. Then
$[K_1,N] \subseteq [K_2,N] \subseteq \cdots$ has a maximal element
$[K_m,N]$. Therefore $[K_n,N] \subseteq [K_m,N]$ for all $n$.
But $G/N$ is soluble, so $G^{(r)} \subseteq N$ for some $r$.
Now $[K_\infty,G^{(r)}] \subseteq K_m$. Take the maximum of $m,r$ to
show that $G \in \qn$.
\end{proof}

In particular this implies an analogue of Sakamoto \cite[Lemma 1.1]{S85}:
\begin{corollary}
\label{C:saka(a)}
Let $G$ be quasi-Noetherian and suppose that $G^{(n)}=G^{(n+1)}$ for some $n$. 
Then $\{[G^{(n)},N]: N \lhd G\}$ has a maximal element.
\qed\end{corollary}

Next, we consider some basic closure properties. 

\begin{proposition}
\label{P:QN1.3}
The class $\qn$ is $\QQQ$-closed.
\end{proposition}
\begin{proof}
This is straightforward since any ascending chain of normal subgroups of $G/N$
lifts to an ascending chain of normal subgroups of $G$. 
\end{proof}

In \cite[Proposition 3.1]{AS24} it is stated that for Lie algebras, a finite direct sum of
quasi-Noetherian Lie algebras is quasi-Noetherian. The proof is
sketched. The analogue for groups is stated next, and we give the proof
as a check.

\begin{proposition}
\label{P:QNdirect}
The class $\qn$ is closed under finite direct products.
\end{proposition}

\begin{proof}
It is enough to prove this for a direct product of two groups.
Let $G = I \times J$ and let $A= I \times \ONE \cong I$ and $B=(I \times J)/A \cong J$.
Then $A,B \in \qn$. Clearly $G^{(n)} = I^{(n)} \times J^{(n)}$ for all $n$. Let
$
N_1 \subseteq N_2  \subseteq \cdots 
$
be an ascending chain of normal subgroups of $G$. Then 
\[
N_1 \cap I  \subseteq N_2 \cap I   \subseteq \cdots 
\]
is an ascending chain of normal subgroups of $I$, and
\[
N_1A/A \subseteq N_2A/A  \subseteq \cdots 
\]
is an ascending chain of normal subgroups of $G/A=B$. By $\qn$ there exist $r,s$ such that
\[
[A^{(r)}, N_\infty \cap A)]   \subseteq   N_r \cap A \qquad
[G^{(s)}, N_\infty]A  \subseteq  N_s  A
\]
However, $I$ and $J$ commute, so
\[
[A^{(r)}, N_\infty \cap A)] = [G^{(r)}, N_\infty \cap A)]
\]
Let $m = \max(r,s)$; then
\begin{equation}
\label{E:Gmeqs}
[G^{(m)}, N_\infty \cap A)]   \subseteq   N_m \cap A \qquad
[G^{(m)}, N_\infty]A  \subseteq  N_m  A
\end{equation}
Now
\[
[G^{(m)}, N_\infty] \subseteq N_mA \cap N_\infty = N_m(A \cap N_\infty)
\]
by the modular law, so
\beqn
[G^{(m+1)}, N_\infty] & \subseteq & [[G^{(m)}, [G^{(m)}, N_\infty]] \\
	& \subseteq & [G^{(m)}, N_m(N_\infty\cap A)] \\
	& \subseteq & [G^{(m)}, N_m][G^{(m)}, N_\infty \cap A] \\
	& \subseteq & N_m (N_m \cap A)\ \mbox{by}\ \eqref{E:Gmeqs}\\
	&=& N_m
\eeqn
Hence $G \in \qn$.
\end{proof}

The analogue of Proposition \ref{P:QN1.3} for quasi-Artinian groups holds, see Sakamoto \cite{S85}. That of Proposition \ref{P:QNdirect} seems not to have been proved, but
a similar method applies. It is stated without proof for Lie algebras in \cite[Section 3, Remark]{A83}.

The classes $\max-\lhd$ of Noetherian groups
and $\min-\lhd$ of Artinian groups are $\EEE$-closed, see Robinson \cite{R72a}.
In contrast,
Sakamoto \cite[Example 5.1]{S85} shows that $\qa$ is not $\EEE$-closed.
A different example shows that  $\qn$ is  
not $\EEE$-closed:

\begin{example}\em
\label{ex:q_max_not_E}
We give an example to show that $\qn$ is not $\EEE$-closed.
Specifically, we construct an abelian-by-simple group that is
not in $\qn$. We do this in several stages.

(1) Let $S = \A_5$, the alternating group on five symbols, which is simple
of order 60. Let $A = \Z_2^5$. Then $S$ acts on $A$ by permuting
factors:
\[
\sigma(a_1,a_2,a_3,a_4,a_5) = (a_{\sigma^{-1}(1)},a_{\sigma^{-1}(2)},a_{\sigma^{-1}(3)},a_{\sigma^{-1}(4)},a_{\sigma^{-1}(5)})
\]

It is convenient to employ mixed notation in which we use additive notation
in $A$ but multiplicative notation in $H$. In particular, the identity in $A$ is $(0,0,0,0,0)$, 
which we denote by ${\bf 0}$.
Let $B$ be the subgroup of $A$ defined by
\[
B = \{(a_1,a_2,a_3,a_4,a_5) : a_1+a_2+a_3+a_4+a_5 = 0 \}
\]
Then $S$ fixes $B$ setwise and acts as automorphisms of $B$.
Let 
$H = B \ltimes S$ be the semidirect product of $B$ by $S$,
determined by the relations
\[
\sigma^{-1}b\sigma = \sigma(b)
\]
together with the products in $B$ and $S$.

(2) We claim that the only subgroups of $B$ invariant under the $S$-action
are $\bf 0$ and $B$. This is the $\Z_2$ version of irreducibility of the
corresponding subspace of $\C^5$. For completeness we give the proof.

Let $C$ be invariant under $S$ and let
${\bf 0} \neq b \in C$. Then $b$ has either 2 or 4 entries equal to 1, and the others are zero.
Applying an even permutation we may assume that either 
\[
b = (1,1,0,0,0) \qquad \mbox{or} \qquad b = (1,1,1,1,0) 
\]
In the first case, acting by suitable odd permutations , $C$ contains all
5-tuples that consists of two 1's and three 0's. These generate $B$,
so $C = B$.

In the second case, acting by a suitable odd permutation shows that
$(0,1,1,1,1) \in C$. Now $C$ contains $(1,1,1,1,0)+(0,1,1,1,1)= (1,0,0,0,1)$.
Now we have reduced the problem to the first case.

(3) We now claim that in $H$ we have $[B,S] = B$.
Let $b \in B, \sigma \in S$. Then 
\[
[b,\sigma] = b^{-1}\sigma^{-1}b\sigma =  b^{-1}(\sigma^{-1}b\sigma) = b^{-1}\sigma(b) \in B
\]
so $[B,S] \subseteq B$. Since $B$ and $S$ are invariant under conjugation by
elements of $S$, so is $[B,S]$. By (2) either $[B,S]=B$ or $[B,S]={\bf 0}$.
But the latter implies that $b^{-1}(\sigma^{-1}b\sigma) = {\bf 0}$, so
$\sigma(b) = b$ for all $\sigma, b$, which is false.

(4) Let $A = \bigoplus_{i=1}^{\infty} B_i$. Let $S$ act diagonally on $A$, so
that
\[
\sigma(a_1,a_2,\ldots ) = (\sigma(a_1), \sigma(a_2), \ldots)
\]
Form the semidirect product $G = A \ltimes S$ for this action.
Then $G$ is abelian-by-simple. The normal subgroup $A$ 
lies in $\qn$ since it is abelian; the quotient $G/A \cong S$
lies in $\qn$ since it is simple (or since it is finite).

(5) We claim that $G$ does not lie in $\qn$. If so, the class $\qn$
is not $\EEE$-closed. To prove the claim, let
\[
A_n = \bigoplus_{i=1}^{n} B_i \oplus \bigoplus_{i=n+1}^{\infty} {\bf 0}
\]
Each $A_n$ is $S$-invariant, hence normal in $G$, and
\[
A_1 \subsetneq A_2 \subsetneq A_3 \cdots
\]
with $A_\infty = \bigcup_{n=1}^\infty A_n = A$. If $G$ is in $\qn$
then there exists $m$ such that $[G^{(m)},A_\infty] \subseteq A_m$.
However, $G^{(m)}$ contains $S$ since $S$ is simple, and
$[S,A_\infty] = [S,A] = A$ applying (3) to each direct summand.
This is a contradiction, so $G \not\in \qn$ and the class $\qn$
is not $\EEE$-closed.
\end{example}

Cleary innumerable variations on this construction can be obtained
using different simple groups and irreducible representations.
We do not state a general result along those lines.

\begin{corollary}
\label{C:qNbyF}
A finite extension of a quasi-Noetherian group need not be quasi-Noetherian.
That is, $(\qn)\fF \not\subseteq \qn$.
\qed\end{corollary}

In contrast to Corollary \ref{C:qNbyF}, we prove a quasi-Noetherian analogue of 
\cite[Lemma 2.1(c)]{S85}, stated there for quasi-Artinian groups:

\begin{proposition}
\label{P:FbyqN}
A quasi-Noetherian extension of a Noetherian group is quasi-Noetherian.
That is, $(\max-\lhd)(\qn) \subseteq \qn$.
\end{proposition}
\begin{proof}
Let $K \lhd G$, with $K \in \max-\lhd$ and $G/K \in \qn$. Consider an ascending chain
\[
N_1 \subseteq N_2 \subseteq \cdots \qquad \mbox{where}\qquad N_\infty = \bigcup_n N_n
\]
Then
\[
K\cap N_1 \subseteq K\cap N_2 \subseteq \cdots \qquad \mbox{and}\qquad K\cap N_\infty = \bigcup_n (K\cap N_n)
\]
Since $K$ is Noetherian, there exists  $m$ such that $K \cap N_\infty = K\cap N_m$.

There is also an ascending chain in $G/K$:
\[
KN_1 \subseteq KN_2 \subseteq \cdots \qquad \mbox{and}\qquad KN_\infty = \bigcup_n KN_n
\]
Since $G/K \in \qn$ there exists $r$ such that, modulo $K$, we have
$[G^{(r)},N_\infty] \subseteq N_r$. That is, $[G^{(r)}, N_\infty]K \subseteq KN_r$.
Therefore
\[
[G^{(r)},N_\infty]  \subseteq  [G^{(r)}, N_\infty]K \subseteq KN_r \\
\]
But also $[G^{(r)},N_\infty] \subseteq N_\infty$ since $N_\infty \lhd G$.
Therefore
\beqn
[G^{(r)},N_\infty] & = & KN_r \cap N_\infty \\
	& = & {N_r(K\cap N_\infty)} \qquad \mbox{by the modular law}\\
	& = & N_r(K \cap N_m) \qquad \mbox{since}\ K \cap N_\infty = K \cap N_m \\
	& \subseteq & N_t \qquad \mbox{where}\ t = \max(r,m)
\eeqn
so $G$ is quasi-Noetherian.
\end{proof}

\begin{corollary}
\label{C:qNbyF2}
$ $

{\rm (a)}
Any quasi-Noetherian extension of a finite group is quasi-Noetherian.
That is, $\fF(\qn) \subseteq \qn$.

{\rm (b)}
Any simple-by-soluble group is quasi-Noetherian. In particular,
any simple-by-abelian group is quasi-Noetherian.

{\rm (c)}
Any finite-by-soluble group is quasi-Noetherian.
\qed\end{corollary}

Example \ref{ex:q_max_not_E} shows that a soluble-by-finite group (indeed, abelian-by-finite)
need not be quasi-Noetherian.
The group-theoretic analogue of \cite[Theorem 3.5]{AS24} holds, with
an analogous proof. For completeness we give it here. 

\begin{theorem}
\label{T:qNbySol}
Any quasi-Noetherian-by-soluble group is quasi-Noetherian.
\end{theorem}

\begin{proof}
Let $K \lhd G$ where $K \in \qn$ and $G/K \in \EEE\fA$. Then
there exists $k$ such that
$G^{(k)} \subseteq K$.
Consider an ascending chain of normal subgroups $N_1 \subseteq N_2 \subseteq \cdots$
 of $G$.
Then $N_1\cap K \subseteq N_2\cap K  \subseteq \cdots$ is an ascending chain 
of normal subgroups of $K$.
Since $K \in \qn$, there exists $m$ such that
\begin{equation}
\label{E:Lkinfty1}
[K^{(m)}, N_\infty\cap K] \subseteq N_m \cap K
\end{equation}
Moreover,
\begin{equation}
\label{E:Lkinfty}
[G^{(k)}, N_\infty] \subseteq [K, N_\infty] \subseteq N_\infty \cap K
\end{equation}
Let $n = \max(k,m)$. Then
\beqn
[G^{(m+k+1)}, N_\infty] & \subseteq & [[G^{(m+k)},G^{(m+k)}],N_\infty] \quad \mbox{by \eqref{L:obvious}}\\
	& \subseteq & [G^{(m+k)},[[G^{(m+k)},N_\infty]]  \quad \mbox{by Lemma \ref{L:TSL}}\\
	& \subseteq &[K^{(m)},N_\infty \cap K]  \quad \mbox{by \eqref{E:Lkinfty}} \\
	& \subseteq & N_m \cap K    \quad \mbox{by}\ \eqref{E:Lkinfty1} \\
	& \subseteq & N_m
\eeqn
so $G \in \qn$.
\end{proof}

The group analogue of \cite[Proposition 3.3]{AS19} also holds, again
with an analogous proof.

For later use in Section \ref{S:FC}, we show that the
quasi-Noetherian and quasi-Artinian properties are preserved by central extensions.

\begin{proposition}
\label{P:qNZ}
The following properties are equivalent:

{\rm (a)} $G \in \qn$.

{\rm (b)} $G/\zeta_1(G) \in \qn$.
\end{proposition}
\begin{proof}
(a) $\Rightarrow$ (b) by $\QQQ$-closure of $\qn$.

(b) $\Rightarrow$ (a) :  Let $Z = \zeta_1(G)$.
Assume that $G/Z \in \qn$. Let $N_1 \subseteq N_2 \subseteq \cdots$
be normal subgroups of $G$. Then there is an ascending chain
\[
N_1Z \subseteq N_2Z \subseteq \cdots
\]
in $G/Z$. So there exists $m$, such that $[G^{(m)}Z, N_nZ] \subseteq N_mZ$
for all $n \geq 1$. Now
\beqn
[G^{(m+1)}Z, N_nZ] &\subseteq & [[G^{(m)}Z, N_nZ],G^{(m)}] \\
	&\subseteq & [N_mZ,G^{(m)}] \\
	&= &[N_m,G^{(m)}][Z,G^{(m)}] \\
	&=& [N_m,G^{(m)}]\ONE \\
	&=& [N_m,G^{(m)}]
\eeqn
\end{proof}
\begin{corollary}
\label{C:qNZ}
For any $n$, the following properties are equivalent:

{\rm (a)} $G \in \qn$.

{\rm (b)} $G/\zeta_n(G) \in \qn$.
\end{corollary}
\begin{proof}
Induction on $n$.
\end{proof}

There are analogues for $\qa$:

\begin{proposition}
\label{P:qAZ}
The following properties are equivalent:

{\rm (a)} $G \in \qa$.

{\rm (b)} $G/\zeta_1(G) \in \qa$.
\end{proposition}

\begin{proof}
(a) $\Rightarrow$ (b) by $\QQQ$-closure of $\qa$.

(b) $\Rightarrow$ (a) :  Let $Z = \zeta_1(G)$.
Assume that $G/Z \in \qa$. Let $N_1 \supseteq N_2 \supseteq \cdots$
be normal subgroups of $G$. Then there is a descending chain
\[
N_1Z \supseteq N_2Z \supseteq \cdots
\]
in $G/Z$. So there exists $m$, such that $[G^{(m)}Z, N_mZ] \subseteq N_nZ$
for all $n \geq 1$. Now
\beqn
[G^{(m+1)}Z, N_mZ] &\subseteq & [[G^{(m)}Z, N_mZ],G^{(m)}] \\
	&\subseteq & [N_nZ,G^{(m)}] \\
	&= &[N_ n,G^{(m)}][Z,G^{(m)}] \\
	&\subseteq& N_n \ONE \\
	&=& N_n
\eeqn
\end{proof}
\begin{corollary}
\label{C:qAZ}
For any $n$, the following properties are equivalent:

{\rm (a)} $G \in \qa$.

{\rm (b)} $G/\zeta_n(G) \in \qa$.
\end{corollary}
\begin{proof}
Induction on $n$.
\end{proof}

\section{Radicals}
\label{S:R}

In this section we recall the definitions of three radicals of groups, 
namely the Fitting radical, the soluble
radical, and the intersection of all minimal prime 
normal subgroups. We investigate
their properties for quasi-Noetherian and quasi-Artinian groups.

\begin{definition}\em
\label{D:QN3.1}
The {\em Fitting radical} $\nu(G)$ or $\mbox{Fit}(G)$ is the product
of all nilpotent normal subgroups of $G$. It is locally nilpotent. 

The {\em soluble radical} $\sigma(G)$ is the product
of all soluble normal subgroups of $G$. It is locally soluble. 

A group is {\em semisimple} if $\sigma(G) = \ONE$. Equivalently, $G$ has no
nontrivial abelian normal subgroup.
\qed\end{definition}

\begin{theorem}
\label{T:solrad}
If $G$ is quasi-Noetherian then $\sigma(G)$ is soluble.
\end{theorem}
\begin{proof}
Suppose for a contradiction that $\sigma(G)$ is not soluble. Since $\LLL \fA^k = \fA^k$,
it follows that for all $k \in \N$ there exists a soluble normal subgroup $J_k$ of 
$G$ of derived length $k$. Let $H_n = \prod_{j=1}^n J_j$ and let
$H_\infty = \prod_{j=1}^\infty J_j = \bigcup_n H_n$.
The $H_n$ form an ascending chain of  normal subgroups of $G$ with union $H_\infty$, 
which is not soluble. Since $G \in \qn$ there exists $m \in \N$ such that
\[
[G^{(m)}, H_\infty] \subseteq H_m
\]
Therefore
\[
[H_\infty^{(m)}, H_\infty] \subseteq H_m
\]
so
\[
H_\infty^{(m+1)} \subseteq [H_\infty^{(m)},H_\infty^{(m)}] \subseteq H_m
\]
and $H_\infty/H_m \in \EEE\fA$. But $H_m \in \EEE\fA$,
so $H_\infty \in \EEE\fA$, a contradiction.

Therefore $\sigma(G)$ is soluble.
\end{proof}

A similar result holds for quasi-Artinian groups:
\begin{theorem}
\label{T:solrad2}
If $G$ is quasi-Artinian then $\sigma(G)$ is soluble.
\end{theorem}
\begin{proof}
Suppose for a contradiction that $\sigma(G)$ is not soluble. Then for all $k \in \N$ there exists a soluble normal subgroup $J_k$ of 
$G$ of derived length $k$. Let $H_n = \prod_{j=n}^\infty J_j$. The $H_n$ form a descending chain of  normal subgroups of $G$ with intersection $H_\infty = \ONE$. 
Since $G \in \qa$ there exists $m$ such that
\[
[G^{(m)}, H_m] \subseteq H_\infty = \ONE
\]
Therefore $[G^{(m)}, H_m] = \ONE$, so $[H_m^{(m)}, H_m] = \ONE$,
hence $H_m^{(m+1)} = \ONE$ and $H_m$ is soluble. But this is a
contradiction.
Therefore $\sigma(G)$ is soluble.
\end{proof}

\begin{lemma}
\label{L:FR1}
For any group $G$, the Fitting radical $\nu(G) \in \fF$ if and only if the
soluble radical $\sigma(G) \in \fF$.
\end{lemma}
\begin{proof}
Similar to~\cite[Chapter 9 Corollary 1.3]{AS74}, which in turn is based on
results of Robinson~\cite{R68}.
\end{proof}

\subsection{Prime and Semiprime Normal Subgroups}

Analogies with ring theory motivate the notions of 
prime and semiprime normal subgroups, and the corresponding
concepts of prime and semiprime groups. Again by analogy with
ring theory, the radical $r(G)$ is defined to be
the intersection of all minimal prime normal subgroups of $G$.
We observe that for any group $G$, the radical $r(G)$ contains the soluble
radical $\sigma(G)$ and if
$G \in \max\!\mbox{-}\lhd$ then $\sigma(G)= r(G)$.
We prove that if
$G$ is quasi-Artinian and $N \lhd G$ then $r(N)$ is the intersection
of finitely many prime normal subgroups of $G$.
Finally, we show that if
$G$ is semisimple quasi-Artinian and every prime normal subgroup of $G$ is
maximal, then $L \in \max\!\mbox{-}\lhd \cap \min\!\mbox{-}\lhd$.

\begin{definition}\em
\label{D:QN4.1}

\noindent{\rm (a)}
A normal subgroup $N \lhd G$ is {\em prime} if and only if $H, K \lhd G$
and $[H,K] \subseteq N$ imply that $H \subseteq N$ or $K \subseteq N$.

\noindent{\rm (b)}
Following \v{S}\v{c}ukin~\cite{S60} we say that a group $G$ is {\em prime} if
and only if $\ONE$ is a prime subgroup. Equivalently, $G$ is prime
if and only if $[H,K] \neq \ONE$ whenever $H, K$ are nontrivial normal subgroups of $G$,
see also Dark~\cite{D68}. Now $N$ is a prime normal subgroup if and only if
$G/N$ is a prime group.

\noindent{\rm (c)}
A normal subgroup $N \lhd G$ is {\em semiprime} if and only if $K \lhd G$
and $K' \subseteq N$ imply that $K \subseteq N$.

\noindent{\rm (d)}
A normal subgroup $N \lhd G$ is {\em irreducible} if and only if 
$N = H\cap K$ where $H,K \lhd G$ implies that $N = H$ or $N=K$.
\qed\end{definition}

Its is clear that any prime normal subgroup is semiprime and irreducible,
and that any maximal normal subgroup is irreducible.

\begin{definition}\em
\label{D:QN4.2}
\noindent{\rm (a)}
A prime normal subgroup $P$ is a {\em minimal prime belonging to} a
normal subgroup $H$ if $P \supseteq H$ and there is no
prime normal subgroup strictly between $P$ and $H$; see Kurata~\cite[Definition 1.8]{K64}.

\noindent{\rm (b)}
The {\em radical} $r_G(N)$ of a normal subgroup $N$ of $G$ is the
intersection of all minimal prime subgroups belonging to $N$; see Kurata~\cite[Definition 1.12]{K64}.
If $G$ is clear we write this as $r(N)$. It follows that $r(N)$ is the 
intersection of all prime normal subgroups containing $N$; see Kurata~\cite[Proposition 1.13]{K64}.

We write $r(G)$ for $r_G(\ONE)$, the intersection of all minimal prime 
normal subgroups of $G$.
\qed\end{definition}

\begin{proposition}
\label{P:QN4.3}
For any group $G$:

\noindent{\rm (a)}
$\sigma(G) \subseteq r(G)$

\noindent{\rm (b)}
If $G \in \max\!\mbox{-}\lhd$ then $\sigma(G)= r(G)$.
\end{proposition}
\begin{proof}
Similar to the proof of Kawamoto~\cite[Theorem 7]{K74}.
\end{proof}

The notation $H \lhd^n G$ indicates that $H$ is an $n$-step subnormal subgroup of $G$, and
$H\ {\rm sn}\ G$ indicates that $H$ is a subnormal subgroup of $G$.
If $\Delta$ is one of the relations $\lhd^n, {\rm sn}$ then $\max-\Delta$
(resp. $\min-\Delta$) denotes the class of groups satisfying the
maximal (resp. minimal) condition for $\Delta$-subgroups.
\begin{proposition}
\label{P:QN4.4}
\noindent{\rm (a)}
Let $G \in \max\!\mbox{-}\lhd^3$. Then $\sigma(G)$ is soluble and
$\sigma(G) \in \max$.

\noindent{\rm (b)}
Let $G \in \min\!\mbox{-}\lhd^2$. Then $\sigma(G)$ is soluble and
$\sigma(G) \in \min$.
\end{proposition}
\begin{proof}
(a) Since in particular $G \in \max\!\mbox{-}\lhd$, it follows that $S = \sigma(G)$
is soluble. Because $G \in \max\!\mbox{-}\lhd^3$ we have $S \in \max\!\mbox{-}\lhd^2$,
so each derived factor $S^{(n)}/S^{(n+1)}$ is abelian with $\max\!\mbox{-}\lhd$,
hence with $\max$. By $\EEE$-closure of $\max$, we have $S \in \max$.

(b) By Robinson~\cite[p.198]{R72a}, $\min\!\mbox{-}\lhd^2 = \min\!\mbox{-}\sn$.
Now apply the analogous argument to part (a) replacing $\max$ by $\min$.
\end{proof}

\begin{lemma}
\label{L:QN4.4}
Let $H \lhd G$ be semiprime and let $K \lhd G$.

\noindent{\rm (a)}
If $K^{(n)} \subseteq H$ for some $n \in \N$, then $K \subseteq H$.

\noindent{\rm (b)}
If $\gamma_n(K) \subseteq H$ for some $n \in \N \setminus \{0\}$, then $K \subseteq H$.
\end{lemma}
\begin{proof}
Use the argument of Aldosray and Stewart~\cite[Lemma 3.2]{AS19}.
\end{proof}

\subsection{Subdirect Products}

\begin{proposition}
\label{P:QN4.6}
Let $G$ be a group and let $\{G_\lambda : \lambda \in \Lambda\}$ be an indexed family of groups.
Then $G$ is isomorphic to a subdirect product of the $G_\lambda$ for $\lambda \in \Lambda$
if and only if for each $\mu \in \Lambda$ there is a surjective homomorphism
$g_\mu: G \to G_\mu$ such that $\bigcap_{\mu \in \Lambda} \ker g_\mu = \ONE$.
\end{proposition}
\begin{proof}
This is standard: see Cohn~\cite[p.99]{C65}.
\end{proof}

\begin{corollary}
\label{C:QN4.7}
Let $\{G_\lambda: \lambda \in \Lambda\}$ be a set of normal subgroups of a group $G$.
If $\bigcap_{\lambda \in \Lambda} G_\lambda = \ONE$, then $G$ is a subdirect
product of the quotients $G/G_\lambda$.
\qed\end{corollary}

\begin{proposition}
\label{P:QN4.8}
If $G \in \max\!\mbox{-}\lhd$ and $N \lhd G$, there exist finitely many prime
normal subgroups $P_1, \ldots, P_m$ of $G$
such that $r(N) = \bigcap_{i=1}^m P_i$.
\end{proposition}
\begin{proof}
Use the argument of Aldosray and Stewart~\cite[Proposition 3.9]{AS19}.
\end{proof}

We generalise this proposition to quasi-Noetherian groups:

\begin{proposition}
\label{P:QNnew}
If $G \in \qn$ and $N \lhd G$. Then there exist finitely many prime
normal subgroups $P_1, \ldots, P_m$ of $G$
such that $r(N) = \bigcap_{i=1}^m P_i$.
\end{proposition}
\begin{proof}
Assume $G \in \qn$. 
%By Theorem \ref{T:QN1.1}, if $\CC$ is a non-empty set
%of normal subgroups of $G$ then there exists $K \in \CC$ and
%$m \in \N$ such that $[G^{(m)},J] \subseteq K$ for every $J \in \CC$ with $K \subseteq J$. 
Let $N \lhd G$. Define $\CC$ to be the set of all finite intersections
$P_1 \cap P_2 \cap \cdots \cap P_k$ of prime normal subgroups $P_i \supset N$.
This contains $G$ so it is non-empty. By Theorem \ref{T:QN1.1}
there exists $K \in \CC$ and
$m \in \N$ such that $[G^{(m)},J] \subseteq K$ for every $J \in \CC$ with $K \subseteq J$. 
In particular $[G^{(m)},J] \subseteq P\cap J$ for every prime normal subgroup $P$ of $G$
containing $N$, since $P \cap J \in \CC$.

Let $\PP(G)$ be the set of all prime normal subgroups of $G$.
Then, intersecting over all $P$ with the above properties,
\[
[G^{(m)},J] \
\subseteq \bigcap \{P\cap J : P\in \PP(G),P\supseteq N\}  = \bigcap\{P: P\in\PP(G),P\supseteq N\}  = r(N)
\]
The group $J$ is an intersection
of prime normal subgroups containing $N$, so $[J^{(m)},J] \subseteq r(N)$.
Thus $J^{(m+1)} \subseteq r(N)$. By Lemma \ref{L:QN4.4}(a), $J \subseteq r(N)$. But 
$r(N) \subseteq J$, so $J=r(N)$. Now $r(N) =  J = \bigcap_{i=1}^m P_i$ for suitable $P_i$.
\end{proof}

\subsection{Radical of a Quasi-Artinian Group}

If $G$ is an Artinian group, the radical $r(N)$ of
any normal subgroup $N \lhd G$ is obviously the intersection
of finitely many prime normal subgroups of $G$. We prove a generalisation:

\begin{theorem}
\label{T:qAfin}
Let $G$ be quasi-Artinian, and $N \lhd G$. Then $r(N)$ is the intersection
of finitely many prime normal subgroups of $G$.
\end{theorem}

\begin{proof}
Assume $G$ is quasi-Artinian. Let $N \lhd G$.
Define $\CC$ to be the set of all finite intersections $P_1 \cap \cdots \cap P_k$
of prime normal subgroups $P_i \supseteq I$. This is non-empty since it contains $G$.
By Theorem \ref{T:QN1.1}, there exists $K \in \CC$ and $m \in \N$ such that $[G^{(m)}, K] \subseteq J$ 
for every $J \in \CC$ with $J \subseteq K$. In particular
\[
[G^{(m)}, K] \subseteq P \cap K
\]
for every prime normal subgroup $P$ of $L$ containing $N$, 
since $P\cap K \in \CC$. Intersecting over all such $P$, 
\[
[G^{(m)}, K] \subseteq \bigcap\{P \cap K: P\in\PP(L), P \supseteq N\} 
	= \bigcap\{P: P\in\PP(L), P \supseteq N\} = r(N)
\]
since $K$ is an intersection of prime normal subgroups containing $N$.
Therefore $[K^{(m)}, K] \subseteq  r(N)$, so $K^{(m+1)} \subseteq  r(N)$.
By Lemma~\ref{L:QN4.4}(a), $K\subseteq  r(N)$. But $r(N) \subseteq K$,
so $K = r(N)$. Then $N = P_1 \cap \cdots \cap P_k$ as required.
\end{proof}

\begin{corollary}
\label{C:subdirect2}
A semisimple quasi-Artinian group is a subdirect product of finitely
many prime groups.
\qed\end{corollary}

Exactly as in Kawamoto~\cite{K74} Corollary 8 we can prove:

\begin{proposition} 
Let $G$ be quasi-Artinian and let $N \lhd G$. Then the following are equivalent:

{\rm (a)}
$N$ is semiprime.

{\rm (b)}
$N = r(N)$. 

{\rm (c)}
$N$ is an intersection of finitely many prime normal subgroups of $G$. \qed

\end{proposition}

\begin{theorem}
\label{T:max+min}
Let $G$ be semisimple quasi-Artinian and suppose that every prime normal subgroup of $G$ is
maximal. Then $L \in \max\!\mbox{-}\lhd \cap \min\!\mbox{-}\lhd$.
\end{theorem}
\begin{proof}
By Corollary~\ref{C:subdirect2}, $G$ is a subdirect product of finitely many
prime groups. Since every prime normal subgroup of $L$ is
maximal, these prime groups are simple, hence lie in $\max\!\mbox{-}\lhd$ and in $\min\!\mbox{-}\lhd$.
By the analogue of~\cite{A83} Lemma 2.4, $G \in \max\!\mbox{-}\lhd \cap \min\!\mbox{-}\lhd$.
\end{proof}

The class $\max-\lhd \cap \min-\lhd$ consists of all groups with a finite
chief series (that is, a  series of normal subgroups that cannot be refined).

\section{Normal Subgroups of Finite Index}
\label{S:NSFI}

Wilson \cite[Theorem A]{W70} proves that any subgroup of finite index of a Noetherian 
(Artinian) group is Noetherian (Artinian).
We prove that any normal or subnormal subgroup of finite index of a 
quasi-Noetherian (quasi-Artinian) group is quasi-Noetherian (quasi-Artinian).
Wilson's proof does not require $K \lhd G$ because it is possible
to pass to the core of $K$ and use $\EEE$-closure of $\max-\lhd$.
This idea cannot be used in the quasi-Noetherian case because
$\qn$ is not $\EEE$-closed. Indeed, Corollary \ref{C:qNbyF} shows
that it is not closed under finite extensions. Thus the
case of a general subgroup of finite index remains open. 
 
The proofs of Theorems \ref{T:wilson_qN} and \ref{T:wilson_qA} were found using Artificial Intelligence (GPT 6.1S0l). The
main idea is to use a theorem of Fisher \cite{F79} on modular lattices, which was 
introduced as a general method to relate chain conditions in lattices and
certain sublattices. Fisher proves:

\begin{theorem}[\bf Fisher]
\label{F:fisher}
Let $\MM$ be a modular lattice and let $G$ be a finite group of automorphisms of $\MM$.
If the sublattice $\MM^G$ of fixed points of $\MM$ under $G$ satisfies any of a number of chain
conditions (in particular the ascending or descending chain condition) then $\MM$ satisfies
the same chain condition.
\qed\end{theorem}

As stated, this theorem is not directly applicable; what we want to prove is that
a chain condition on $\MM$ implies the same condition on a sublattice (which can
be defined as $\MM^G$ for suitable $G$). Instead, we use ideas from Fisher's proof,
namely \cite[Lemma 2.1]{F79}, restated below as Lemma \ref{L:fisher}. 
First, we describe the set-up for Fisher's theorem.

Let $F$ be a finite group. Then an {\em $F$-lattice} is a lattice $\LL$
together with a group homomorphism $\theta:F \to \aut(\LL)$, where
$\aut(\LL)$ is the automorphism group of $\LL$, which comprises all
bijective lattice homomorphisms $\LL \to \LL$. There is an {\em $F$-action}
$\LL\times F \to \LL$, denoted by $(x,f) \mapsto x^f$, where
\[
x^f = (\theta(f))(x) \qquad x \in \LL, f \in F
\]

An {\em $F$-lattice polynomial} is a map $p:\LL \to L$  where
$p(x)$ is formed from each $x \in \LL$ by repeated applications
of the operations $\wedge$, $\vee$, and $x \mapsto x^f$ for specific choices of $f \in F$.
For example, if $f_1, \ldots f_6 \in G$ then
\[
p(x) = (x^{f_1} \vee x^{f_2} \vee x^{f_3}) \wedge  (x^{f_4} \vee x^{f_5})^{f_6}
\]
is an $F$-lattice polynomial.

We rewrite \cite[Lemma 2.1]{F79} as:

\begin{lemma}[\bf Fisher]
\label{L:fisher}
Let $F$ be a finite group. Then
there exist finitely many $F$-lattice polynomials $p_1, \ldots,p_t$ such that 
whenever $\MM$ is a modular $F$-lattice, we have:

{\rm (a)} All values $p_i(x)\ \ (x \in \MM)$ are fixed by $F$. That is,
$p_i(x)^f = p_i(x)$ for all $f \in F$ and $1 \leq i \leq t$.

{\rm (b)} If $x \leq y \in \MM$ and $p_i(x)=p_i(y)$ for $1 \leq i \leq t$,
then $x=y$.

\end{lemma}
\begin{proof}
See Fisher \cite{F79} Lemma 2.1 for a faithful action. If $F$ does not act faithfully,
let $F$ act regularly on the Boolean lattice $\PP(F)$ of all subsets of $F$,
and apply the lemma to the elements $(x,\emptyset)$ and $(y,\emptyset)$ of $\MM
\times \PP(F)$, on which the $F$-action is faithful.
\end{proof}

Condition (a) states that $p$ is {\em $F$-invariant}, while condition (b) states that
the $p_i$ collectively {\em separate the points} of $\MM$.
We emphasise that for any given abstract group $F$ 
the $F$-lattice polynomials $p_j$ are {\em universal}:
they take the same form for all $F$-lattices $\MM$.

\subsection{Quasi-Noetherian Case}

The first main result of this section is a quasi-Noetherian analogue of
Wilson \cite[Theorem A]{W70} for Noetherian groups:

\begin{theorem}
\label{T:wilson_qN}
If $G$ is quasi-Noetherian and $K$ is a normal subgroup of finite index in $G$,
then $K$ is quasi-Noetherian.
\end{theorem}

\begin{proof}
Let $\LL$ be the set of all normal subgroups $H \lhd K$, ordered by inclusion, which
in this proof we
write as $\leq$ for compatibility with lattice notation.
Then $\LL$ is a modular lattice. If $A,B \in \LL$ the lattice operations are  $A \vee B = AB, A \wedge B = A \cap B$.

Since $K \lhd G$, the group $G$ acts on $\LL$ by conjugation,
$H \mapsto H^g = g^{-1}Hg$. This action is by automorphisms of $\LL$. Moreover, $K$
acts trivially, so $F=G/K$ acts on $\LL$. By assumption, $F$ is finite.

Define a relation $\preceq$ on $\LL$ by
\begin{equation}
\label{E:preceq_def}
A \preceq B \iff [A,K^{(r)}] \leq B\quad \mbox{for some}\ r \geq 0\quad (A,B \in \LL)
\end{equation}
This need not be a partial order, but we can
define $A \sim B$ if $A \preceq B$ and $B \preceq A$. We claim that $\sim$ is a lattice
congruence. 

Clearly $\sim$ is reflexive. It is also transitive. Suppose that $A \preceq B \preceq C$,
so that 
$[A,Y] \leq B$ and $[B,Z] \leq C$ with $Y=K^{(r)}$ and $Z=K^{(s)}$. We
may assume $r=s$, so $Z = Y$. Then $[A,Y,Y] \leq C$. By Lemma \ref{L:3SL},
$[A,K^{(r+1)}] \leq C$; that is, $A \preceq C$.
Moreover, if $[A,K^{(r)}] \leq B$ and $D \in \LL$, then $[AD,K^{(r)}] \leq BD$
and $[A\cap D, K^{(r)}] \leq B \cap D$, so $\sim$ is a lattice
congruence.

Therefore we can form the quotient lattice $\LL/\sim$, which is modular by Lemma \ref{L:modular_quot}.
If $A \leq B$ the relation $A \sim B$ means that $[B,K^{(r)}] \leq A$ for some $r$, since
$[A,K^{(s)}] \leq A \leq B$ for any $s$.

Now consider an ascending chain $N_0 \leq N_1 \leq \cdots$ of normal subgroups
of $K$, so that each $N_i \in \LL$. Consider the lattice polynomials $p_j$ corresponding to $F$
in Lemma \ref{L:fisher}, where $1 \leq j \leq t$. Finite products and intersections commute with ascending unions, and the $p_j$ are lattice polynomials,
so the chain 
\begin{equation}
\label{E:pjNi}
p_j(N_1) \leq p_j(N_2) \leq \cdots
\end{equation}
 is also ascending. Its union is $p_j(N_\infty)$.

Moreover, $p_j(N_i)$ and $p_j(N_\infty)$ are {\em normal} subgroups of $G$,
because each $p_j$ is $F$-invariant, $F = G/K$, and $N_i \lhd K$. Thus for each $j$ 
the ascending chain \eqref{E:pjNi} consists of of normal subgroups of $G$.

Since $G$ is quasi-Noetherian, for each $j$ there exists $m(j)$ such that
$[p_j(N_\infty),G^{(m(j))}] \leq p_j(N_{m(j)})$. Let $m$ be the maximum of the $m(j)$;
then $[p_j(N_\infty),G^{(m)}] \leq p_j(N_m)$ for all $j$. In particular,
$[p_j(N_\infty),K^{(m)}] \leq p_j(N_m)$ for all $j$. By \eqref{E:preceq_def}, $p_j(N_\infty) \leq p_j(N_m)$ for all $j$.

For $L \in \LL$, denote the
image of $L$ in $\LL/\sim$ by $\overline{L}$. Then 
%$\overline{N_\infty} \leq \overline{N_m}$, and 
Lemma \ref{L:fisher} implies that $\overline{N_\infty} = \overline{N_m}$.
In particular, $\overline{N_\infty} \preceq \overline{N_m}$, so $[K^{(r)}, N_\infty] \leq N_m$
for some $r$, by \eqref{E:preceq_def}. Thus $K$ is quasi-Noetherian.
\end{proof}

\begin{corollary}
If $K$ is a subnormal subgroup of finite index in $G$, and $G$ is
quasi-Noetherian, then $K$ is quasi-Noetherian.
\end{corollary}
\begin{proof}
Use induction on the subnormal depth of $K$.
\end{proof}

\subsection{Quasi-Artinian Case}

The second main result of this section is a quasi-Artinian analogue of
Wilson \cite[Theorem A]{W70} for Artinian groups:

\begin{theorem}\label{T:wilson_qA}
If $G$ is quasi-Artinian and $K$ is a normal subgroup of finite index in $G$,
then $K$ is quasi-Artinian.
\end{theorem}
\begin{proof}

We use one implication of Fisher’s theorem \ref{F:fisher}: if a finite group acts on a modular lattice, the descending chain condition for its fixed elements implies the descending chain condition for the whole lattice.

Again denote inclusion by $\leq$.                            
Let $P =  K^{(\omega)} = \cap_{n\geq 1} K^{(n)}$. Since  $K^{(n)} \lhd G$, 
the quasi-Artinian property gives $t \geq 1$ such that  $K^{(t+1)} = [K(t),K(t)] \leq [G(t),K(t)] \leq P \leq K^{(t+1)}$. Thus $P =  K^{(r)}$ for $r = t+1$, and
 $K^{(n)} = P$ for $n \geq r$. In particular, $P$ is perfect and normal in $G$. For $A \lhd K$, define $c(A) = [P,A]$. Normality gives $c(AB) = c(A)c(B)$, and the three-subgroup lemma gives $c(A) = [[P,P],A] \leq [[P,A],P] = c(c(A)) \leq c(A)$. Hence $c$ is idempotent. 
 
 The set  $\LL = \{A \lhd K : c(A) = A\}$, ordered by inclusion (here denoted $\leq$), is a lattice with $A \vee B=AB$ and $A\wedge B=c(A\cap B)$. (It is not a lattice if we take $A\wedge B=A\cap B$: see Remark \ref{R:cap_not}.) The proof is easy but we give it 
for completeness and to check the AI's claims. Suppose that $A,B \in \LL$. Then
$c(A) = [P,A] = A$ and $c(B) = [P,B] = B$. Now $c(A \vee B) = c(AB) = [P,AB]
= [P,A][P,B] = c(A)c(B) =AB$. Therefore $A \vee B \in \LL$. Moreover,
$c(A \wedge B) = c(c(A\cap B)) = c(A\cap B) = A \wedge B$ since $c$ is idempotent, 
so $A \wedge B \in \LL$.
Indeed, any $D \leq A\cap B$ with $D \in \LL$ satisfies $D =c(D) \leq c(A\cap B)$.

We must also show that $A \vee B$ is the least upper bound of $A$ and $B$ with respect to inclusion, which is clear since $AB$ is the subgroup
generated by $A$ and $B$; and that $A \wedge B$ is the greatest upper bound of $A$ and $B$ with respect to inclusion, which follows since $C \subseteq D$ implies that
$c(C) = [P,C] \subseteq [P,D] = c(D)$. 

Finally, for $A \leq C$, we have
 $(A\vee B)\wedge C =c((AB)\cap C)=c(A(B\cap C)) =Ac(B\cap C)=A\vee (B \wedge C)$. Thus $\LL$ is modular. 
 
 Fisher's Theorem \ref{F:fisher} for the descending chain condition therefore applies to $\LL$. 
 Conjugation induces an action of the finite group $F = G/K$ on $ \LL$. Its set of fixed elements 
 $\LL^F$ consists exactly of the members of $\LL$ that are normal in $G$. 
 For a descending chain $A_i \in \LL^F$, since $G$ is quasi-Artinian and $P \leq G^{(m)}$, we see that for some $m$,
 \[
 A^{(m)} = [P, A^{(m)}] \leq [G, A^{(m)}] \leq A_\infty \leq A_m \qquad A_\infty = \cap_i A_i
 \]
so the chain stabilises. That is, $\LL^F$ satisfies the descending chain condition.

Theorem \ref{F:fisher} now implies that  $\LL$ satisfies the descending chain condition. Let $N_1 \geq N_2 \geq \cdots$ be normal subgroups of $K$. The descending chain $c(N_i) \in\LL$ stabilises:  $c(N_i) = K$ for $i \geq s$ . 
 Then $K \leq \cap_i N_i = N_\infty$. For $m \geq \max(r,s)$, 
\[
[K^{(m)},N^{(m)}] = [P,N^{(m)}] = K \leq N_\infty
\] 
 Thus $K$ is quasi-Artinian. 
\end{proof}

\begin{corollary}
If $K$ is a subnormal subgroup of finite index in $G$, and $G$ is
quasi-Artinian, then $K$ is quasi-Artinian.
\end{corollary}
\begin{proof}
Use induction on the subnormal depth of $K$.
\end{proof}

Again we cannot trivially remove the condition that $K$ be normal (or subnormal)
by passing to its core. The examples that
Sakamoto \cite{S85} uses to prove that $\qa$ is not $\EEE$-closed
have the form $G= \Z \wr S$ where $S$ is any non-abelian simple group.
If we take $S$ to be finite then $G \in (\qa)\fF$ but is not in $\qa$.

\begin{remarks}\em
\label{R:cap_not}
$ $

{\rm (a)}
We noted, in the proof of Theorem \ref{T:wilson_qA}, that $\LL$ is not
a lattice if we use the intersection $A\cap B$ as the meet operation. 
This is related to Sakamoto's Property $P$: a group $G$ has this property
if $[A,B\cap C] = [A,B] \cap [A,C]$ for all normal subgroups $A,B,C$.
This implies that $\LL$ is a lattice with meet operation $\cap$.

{\rm (b)}
Sakamoto \cite[Proposition 2.3]{S85} does not assume $K \lhd G$, but he requires
$G/{\rm core}_G(H)$ to be soluble and ${\rm core}_G(H)$ to have his
Property $P$. The proof differs from the one above.

{\rm (c)} Sakamoto \cite[Example 5.4]{S85} points out that the quaternion
group of order 8 does not have Property $P$. This group is nilpotent
and finite, and in particular has no perfect subgroups. We present
another example, closer to the situation of Theorem \ref{T:wilson_qA}.
Let $S={\rm SL}_2(\Q)$ be the group of $2 \times 2$ matrices over $\Q$
with determinant 1. The centre $Z$ of $S$ consists of $\pm I$  where $I$ is
the identity matrix, and $S/Z$ is simple. The group $S$ is perfect, $S = S'$.

Let $G = (S\times S)/N$ where $N = \{ (I,I), (I,-I)\} \subseteq S \times S$.
This identifies the centres $Z_1, Z_2$ of the two direct factors. 
Clearly $G$ is perfect. The subgroups
$S \times \ONE$ and $\ONE \times S$ project into $G$ to give
two subgroups $S_1,S_2 \cong S$ with $S_1\cap S_2 = W$, where $W$
is the projection of $Z_1 \times Z_2$ and is central in both $S_1$ and $S_2$.
Now
\beqn
[G, S_1 \cap S_2] &=& [G,W] = \ONE \\
{[G,S_1] \cap [G,S_2]}  &=& S_1 \cap S_2 = W
\eeqn
so property $P$ fails for $G$ perfect. Although $G$ is not soluble,
it does lie in $(\qn) \cap\, (\qa)$,
indeed in $(\max-\lhd) \cap (\min-\lhd)$.
\end{remarks}

\subsection{Lie Algebra Analogues}
Many results on quasi-Noetherian and quasi-Artinian groups are analogous to
(indeed, were inspired by) known results for Lie algebras. However,
the natural Lie algebra analogues of Wilson \cite[Theorem A]{W70}, Theorem \ref{T:wilson_qN}, and Theorem \ref{T:wilson_qA},
turn out to be false.

Fisher's theorem does not apply in the Lie algebra context 
because there is no sensible finite group
action to characterise the ideals of $K$ that are also ideals of $L$.
So any proof would have to proceed along different lines. Moreover, the
theorem that a subgroup of finite index contains a normal subgroup of finite index
is false for Lie algebras, where `index' becomes `codimension'.

 Amayo \cite[Section 4]{A76} constructs an infinite-dimensional
simple Lie algebra (over any field $\fk$) with a subalgebra of codimension 1.
Moreover, Amayo's example shows that a subalgebra of finite index
in a quasi-Artinian Lie algebra need not be quasi-Artinian, as we now explain.

\begin{example}\em
\label{ex:no_wilson_A}
The construction
is as follows. For simplicity we assume that $\fk$
has characteristic zero, but this condition can be removed 
using more detailed results of Amayo \cite{A76}.

For integers $i,j$, let
\begin{equation}
\label{E:binom}
\lambda_{ij} = \binom{i+j}{i+1}-\binom{i+j}{j+1}
\end{equation}
Here $\binom{m}{n}$ is the usual binomial coefficient, except that:

\qquad If $m<0, n<0$, or $m < n$ then $\binom{m}{n}=0$.

\qquad If $m \geq -1$ then $\binom{m}{0}=1$.

\begin{lemma}
\label{L:lambda=0}
For $i, j \geq -1$ we have $\lambda_{ij}=0$ if and only if $i=j$.
\end{lemma}
\begin{proof}
Clearly $\lambda_{ii}=0$ for all $i \geq -1$.

Let $i,j \geq 0$. Then $\lambda_{ij}=0$ if and only if
$\binom{i+j}{i+1}-\binom{i+j}{j+1}$. That is, $(i+1)!(j-1)! = (i-1)!(j+1)!$,
which reduces to $i(i+1)=j(j+1)$. Therefore $i=j$.

It remains to consider the case where one or more of $i,j = -1$.
If $i=j = -1$ we are back in the case $i=j$. Suppose that
$i=-1, j \geq 0$. Then
\[
\lambda_{-1,j} = \binom{j-1}{0}-\binom{j-1}{j+1} = 1- 0 = 1
\]
since $j-1 < j+1$. 
Finally suppose that $i \geq 0, j=-1$. Then
\[
\lambda_{i,-1} = \binom{i-1}{i+1}-\binom{i-1}{0} = 0-1 = -1
\]
\end{proof}

Define a Lie algebra $S$ to consist of all semi-infinite sequences
\[
\tau = (\tau_{-1},\tau_0,\tau_1, \tau_2, \ldots)
\]
of elements $\tau_i \in \fk$,
with the obvious scalar multiplication and Lie bracket given by

\begin{equation}
\label{E:lambdaij}
[\tau,\phi]_i = \sum_{s+t=i} \lambda_{st}\tau_s\phi_t
\end{equation}
The choice \eqref{E:binom} for the $\lambda_{ij}$ ensures that this defines a Lie algebra;
see Amayo \cite[Lemma 1.5]{A76}.
Moreover, when $i,j \geq -1$, the $\lambda_{ij}$ are nonzero except for the $\lambda_{ii}$
by Lemma \ref{L:lambda=0}.

Define 
\[
T = \{\tau \in S: \tau_{-1}=0 \} 
\]
This is a subalgebra of $S$ and clearly has codimension 1.
Amayo proves that $S$ is simple. Thus, in particular, $S$ lies in
$\max-\lhd$ and $\min-\lhd$, hence also in $\qn$ and $\qa$. 

For $n \geq 0$ Let
\[
U_n = \{ \tau \in T: \tau_0 = \cdots = \tau_{n-1} = 0\}
\]
By \eqref{E:lambdaij}, each $U_n$ is an ideal of $T$, and
\[
T=U_0 \supseteq U_1 \supseteq U_2 \supseteq \cdots \qquad U_\infty = \bigcap_n U_n = \{0\}
\]
Suppose that $T \in \qa$. Then there exists $m \geq 0$ such that
\[
[T^{(m)}, U_m] \subseteq U_\infty = 0
\]
so $T^{(m)}$ centralises $U_m$. Inductively, $T^{(m)} = U_{2^m-1} \neq \{0\}$,
therefore $[U_{2^m-1},U_m] = 0$. This is obviously false,
so $T$ is not quasi-Artinian.
\end{example}

The analogous question for quasi-Noetherian Lie algebras also
has a negative answer. We now construct a Noetherian (hence also quasi-Noetherian) Lie algebra that has a codimension-1 ideal that is not quasi-Noetherian 
(hence also not Noetherian).

\begin{example}\em
\label{ex:no_wilson_N}
Let $\fk$ be any field of characteristic $\neq 2$. (We deal with the
characteristic $2$ case later.)  Let $S = {\rm \bf sl}_2(\fk)$ be the
special linear Lie algebra of $2\times 2$ trace zero matrices over $\fk$. Then
$S$ is simple (Humphreys \cite[Section 2.1, Example]{H72}) of dimension 3; in particular, $S'=[S,S] = S$. Let
$V = \fk[t]$ be the polynomial ring over $\fk$. Let $T = \fk\{\theta\}$
be a 1-dimensional Lie algebra spanned by an element $\theta$, and define
$A = V \oplus V$.

Consider $A$ to be an abelian Lie algebra, so that
any linear map $A \to A$ is a derivation. We may then form
the split extension (semidirect product)
\[
L = A \rtimes (S \oplus T)
\]
with actions
\beqn
{[(p,q),\sigma]} &=& {(p.\sigma,q.\sigma)} \quad (\sigma \in S)\\
{[(p,q),\theta]} &=& {(tp,tq)} 
\eeqn
Let
\[
K = A \rtimes S 
\]
Then $K \lhd L$ and $\dim L/K = 1$. Also
\[
K' = [A+S,A+S] = [A,A]+[S,A]+[A,S]+[S,S] = \{0\}+A+A+S = K
\]
so $K^{(m)} = K$ for all $m \geq 1$.

Let
\[
P_n = \{p \in \fk[t]: \partial p \leq n \} \qquad I_n = P_n \oplus P_n \subseteq A
\]
Then $I_n \lhd K$ since the $S$-action does not increase the degree.
The $I_n$ form an increasing sequence of ideals of $K$:
\[
I_1 \subseteq I_2 \subseteq \cdots \qquad I_\infty = \bigcup_n I_n = A
\]
Therefore $K$ is not Noetherian. More strongly, the same ascending sequence 
shows that it is not quasi-Noetherian. We have
\[
[K^{(m)},I_\infty] = [K,A] = [A+S,A] = [A,A]+[S,A] =  A
\]
which is not contained in $I_m$ for any finite $m$. Therefore
$K$ is not quasi-Noetherian.

In contrast, $L$ is Noetherian, hence in particular quasi-Noetherian.
To prove this we first characterise ideals of $L$ that lie inside $A$, as follows:

\begin{lemma}
\label{L:ideal=H+H}
The ideals $I$ of $L$ with $I \subseteq A$ are precisely the subalgebras of the form
$I = H \oplus H$,
where $H$ is a ring-theoretic ideal of $\fk[t]$. 
\end{lemma}

\begin{proof}
Obviously any such $H\oplus H$ is an ideal of $L$ contained in $A$.

For the converse,
consider the following three matrices in $S$:
\[
\alpha = \Matrix{0 &1 \\ 0 & 0} \qquad \beta = \Matrix{0 &0 \\ 1 & 0} \qquad 
\gamma = \Matrix{0 &1 \\ 1 & 0}  
\]
All three have trace zero, so belong to $S$. 
Let $(p,q) \in I \subseteq V$. Then 
\[
(p,q).\alpha = (0,p) \qquad (p,q).\beta = (q,0) \qquad(p,q).\gamma = (q,p) 
\]
all lie in $I$,
so $I$ also contains $(p,0)$, $(0,q)$, $(0,p)$, and $(q,0)$. Moreover,
acting by $\theta$ shows that
$I$ contains $(tp,0)$, $(0,tq)$, $(0,tp)$, and $(tq,0)$.
Iterating, $I$ contains $(t^ap,0)$, $(0,t^aq)$, $(0,t^ap)$, and $(t^aq,0)$
for any $a \geq 1$. Taking linear combinations, $I$ contains
all elements $(f(t)h,g(t)k)$ where $h,k$ are any linear combinations of $p,q$.
That is, $I$ contains $H \oplus H$ where $H$ is the ring-theoretic ideal
of $\fk[t]$ generated by $p,q$.
Indeed, since $\fk[t]$ is a principal ideal domain, $H$ is a principal ideal
$H = \langle h \rangle$ for some $h \in \fk[t]$.  
\end{proof}

We now continue the analysis of the Lie algebra $L$, and prove that
it is Noetherian.
Consider any ascending chain of ideals of $L$ that are contained in $A$:
\begin{equation}
\label{E:asc_chain_I}
I_1 \subseteq I_2 \subseteq \ldots
\end{equation}
By Lemma \ref{L:ideal=H+H}, there are ring-theoretic ideals $H_i$ of $\fk[t]$ such that $I_i = H_i \oplus H_i$,
so the  $H_i$ form an ascending chain of ring-theoretic ideals
of $\fk[t]$. But this ring is Noetherian (indeed, a principal ideal domain), 
so the chain stops at some $H_m$. Therefore the chain \eqref{E:asc_chain_I}
stops at $I_m$.

Restated in (Lie algebra) module language, we have proved that the $L$-module
$A$ satisfies the ascending chain condition $\max-L$ for $L$-submodules.
Moreover, $L/A$ is 4-dimensional, so it also satisfies $\max-L$. But 
it is well known that $\max-L$ is an $\EEE$-closed class of $L$-modules.
This can be proved by the usual modular lattice argument, or
deduced from the same result for rings (See for example Rowen \cite[Proposition 0.2.19]{R88}) by passing to the universal
enveloping algebra $U(L)$. Therefore
$L$ satisfies $\max-L$; that is, $L$ is Noetherian as a Lie algebra
(hence also quasi-Noetherian).

When $\fk$ has characteristic 2, the algebra ${\rm \bf sl}_2(\fk)$
is not simple (it is actually nilpotent), so this construction fails.
However, we can use a similar
construction where $S = {\rm \bf sl}_3(\fk)$ (which is simple (Humphreys \cite[Chapter 2, Exercise 6]{H72}) of dimension $8$, and $A = V\oplus V \oplus V$.
The proof is essentially the same, but using obvious $3 \times 3$ matrices
in place of $\alpha, \beta,\gamma$.
\end{example}

These two examples show that there are no Lie algebra analogues of Theorems \ref{T:wilson_qN} and \ref{T:wilson_qA}, nor of Wilson's original theorems
for subgroups of finite index in Noetherian and Artinian groups.

\section{Relations between Noetherian and Artinian Conditions}
\label{S:RNAC}

We now discuss relations between the usual Noetherian and Artinian conditions
$\max$-$\lhd$ and $\min$-$\lhd$, and the analogous quasi-Noetherian and 
quasi-Artinian conditions $\qn$ and $\qa$. We first show that
a semisimple Artinian group, in which every proper prime
normal subgroup
is maximal, is Noetherian. We give an example to show that
a semisimple quasi-Noetherian group need not be Noetherian,
and an example of
a semisimple locally finite group that is both quasi-Artinian and
quasi-Noetherian, but neither Artinian nor Noetherian.

The next examples are well known; see \cite{K55,R72a}.

\begin{example}\em
\label{ex:NandA}
(a) An Artinian group need not be Noetherian. 
Let $G = C_{p^\infty}$. Then $G \in \min\!\mbox{-}\lhd$, but
$G \not\in \max\!\mbox{-}\lhd$.

(b) A Noetherian group need not be Artinian. 
Let $G = (\Z,+)$. Then $G \in \max\!\mbox{-}\lhd$, but
$G \not\in \min\!\mbox{-}\lhd$.
\qed\end{example}

\begin{lemma}
\label{L:subdirect_chain}
Let $\fX$ be any of the classes $\max\!\mbox{-}\lhd^n (n \geq 1)$, $\max\!\mbox{-}\mathrm{sn}$,
$\min\!\mbox{-}\lhd^n (n \geq 1)$, $\min\!\mbox{-}\mathrm{si}$.
Then $G$ is a semisimple $\fX$-group
if and only if $L$ is a subdirect sum of a finite number of prime $\fX$-groups.
\end{lemma}
\begin{proof}
Analogous to \cite[Lemma 2.7]{A83}.
\end{proof}

\begin{theorem}
\label{T:prime_max}
If $G \in \max\!\mbox{-}\lhd$, every proper prime normal subgroup of $G$ is maximal, 
and $\nu(G) \in \fF$, then $G \in \min\!\mbox{-}\lhd$.
\end{theorem}
\begin{proof}
As in~\cite[Theorem 3.14]{AS21}.
\end{proof}

\subsection{The Socle}

The {\em socle} $\soc (G)$ of a group $G$ is the product of its minimal normal subgroups,
if any exist, and $\ONE$ otherwise; see Robinson~\cite{R96}.
The following properties are well known, but
we include a proof for completeness.

\begin{lemma}
\label{L:socle}
Let $G$ be a group. Then 

{\rm (a)}
The socle $\soc(G)$ is the direct product of a subset of
the minimal normal subgroups. (If this set is empty we define the product to be $\ONE$.)

{\rm (b)}
If $G$ is semisimple then any normal subgroup $I \subseteq \soc(G)$ is the direct sum of 
some subset of minimal normal subgroups.

{\rm (c)}
If $G$ is semisimple then $\soc(G)$ is the direct product of all minimal normal subgroups.
\end{lemma}

\begin{proof}
(a) As for Lemma 4.1 of~\cite{AS74} Chapter 13 p. 263.

To prove (b), let $M \lhd G$, and $M \subseteq \soc(G)= \mathrm{Dr}_{\lambda \in A} M_\lambda$
where the $M_\lambda$ are minimal normal subgroups. Split $A$ into two disjoint subsets:
\beqn
A_0 &=& \{\lambda \in A: M \cap M_\lambda = \ONE \} \\
A_1 &=& \{\lambda \in A: M \cap M_\lambda \neq \ONE \}
\eeqn
We claim that $M = \mathrm{Dr}_{\lambda \in A_1} M_\lambda$.

If $\lambda \in A_1$ then $M \supseteq M_\lambda$ by minimality.
So $M \supseteq \mathrm{Dr}_{\lambda \in A_1} M_\lambda$. Quotienting
by $\mathrm{Dr}_{\lambda \in A_1} M_\lambda$ we may assume that $A_1 = \emptyset$,
and we must then prove that $M=\ONE$. Let $\lambda \in A_0$. Since
\[
[M,M_\lambda] \subseteq M\cap M_\lambda = \ONE
\]
we have
\[
[M, \mathrm{Dr}_{\lambda \in A_0} M_\lambda] = \ONE
\]
so $M \subseteq \zeta_1(\mathrm{Dr}_{\lambda \in A_0} M_\lambda)$
which is an abelian normal subgroup of $G$, hence $\ONE$ by semisimplicity.
Therefore $M=\ONE$.

Part (c) follows immediately from part (b).
\end{proof}

\subsection{When Artinian Implies Noetherian}

The analogue of Lemma 3.18 of \cite{AS21} is:
\begin{lemma}
\label{L:ASfin}
Let $G$ be semisimple Artinian. 
Then $G$ has only a finite number of distinct minimal normal subgroups.
\end{lemma}
\begin{proof}
The same as~\cite[Lemma 3.18]{AS21}.
\end{proof}

\begin{theorem}
\label{T:ssApmax}
Let $G$ be a semisimple Artinian group, and suppose that every proper prime
normal subgroup of $G$
is maximal. Then $G$ is Noetherian.
\end{theorem}
\begin{proof}
We may assume $G \neq \ONE$. Since $G$ is Artinian it has at least one minimal normal subgroup.
Let the minimal normal subgroups of $G$ be $M_\alpha$ for $\alpha$ in some index set $\AA$. By Lemma~\ref{L:ASfin},
$\AA$ is finite. Let $M = M_\alpha$
for some $\alpha \in \AA$.  Let $P_\alpha$ be a normal subgroup of $G$ which is maximal with 
respect to not containing $M$. (Using transfinite induction it
is easy to see that such a normal subgroup exists, because
any normal subgroup $N \lhd G$ either contains $M$ or
satisfies $N \cap M = \ONE$. See the proof of~\cite[Theorem 13.8]{AS21}
for details in the Lie algebra case.)

We claim that $P_\alpha$ is a prime normal subgroup of $G$. If not, there exist 
$A, B \lhd L$ such that $A \not \subseteq P_\alpha$, $B\not \subseteq P_\alpha$,
but $[A,B] \subseteq P_\alpha$. Now $AP_\alpha\supsetneq P_\alpha$, so 
$AP_\alpha \supseteq M$.
Similarly $BP_\alpha \supseteq M$. Therefore $M' \subseteq [AP_\alpha, BP_\alpha] \subseteq
[A,B]  [A,P_\alpha][P_\alpha,B][P_\alpha,P_\alpha] \subseteq P_\alpha$
by Lemma \ref{L:comm_prod}.

Since $M$ is minimal, either $M'=\ONE$
or $M'=M$. But $G$ is semisimple so $M' \neq \ONE$. Therefore $M'=M$
so $M \subseteq P_\alpha$, a contradiction. Therefore $P_\alpha$ is a prime normal subgroup, 
and $G/P_\alpha$ is prime.

If $N = \cap_{\alpha \in \AA} P_\alpha \neq \ONE$, then $N$ contains 
some minimal normal subgroup $M_\beta$. But $M_\beta \not\in P_\beta$ so
this is impossible. Thus $N = \ONE$. Each $G/P_\alpha$ is simple
since $P_\alpha$ is maximal, so each $G/P_\alpha$ is Noetherian. 
Since $\AA$ is finite, Lemma~\ref{L:subdirect_chain} implies that
$G \in \max-\lhd$.
\end{proof}

\subsection{Semisimple Quasi-Noetherian does not Imply Noetherian}

We know that a quasi-Noetherian group need not be Noetherian, because
every soluble group is quasi-Noetherian and there exist non-Noetherian
soluble groups --- indeed, abelian ones, for example $C_{p^\infty}$ for any prime $p$.
However, nontrivial soluble groups are not semisimple.

We now construct a semisimple quasi-Noetherian group that is not Noetherian
using the wreath product. We recall the definition:

\begin{definition}\em
\label{D:wreath}
Let $H,K$ be groups, and let $H^K$ be the set of all functions $\phi:K \to H$. Under pointwise multiplication, this set is a group, namely the complete direct product of $|K|$ copies of $H$.
Now $K$ acts on $H^K$ as a group of automorphisms as follows. If 
$b\in K, \phi \in H^K$, then 
\[
\phi^b(x)=\phi(bx) \qquad x \in K 
\]
The {\em Cartesian} (or {\em complete}){\em wreath product} of $H$ and $K$
is the semidirect product $H \bar{\wr} K = H^K \rtimes K$. Explicitly, this 
is the set of all $(\phi,b)\in H^K \times K$ with product
\[
(\phi,b)(\psi, c)=(\phi^c\psi,bc)
\]
If $H^K$ is replaced by the subgroup $ H^{(K)}$ of all functions with finite support
(that is, functions with value $1$ except for a finite set of points), we obtain a subgroup 
$H \wr K$ of $H \bar{\wr}K$, called the {\em wreath product} of $H$ and $K$.

The group $H^K \rtimes \ONE$ (respectively $H^{(K)} \rtimes \ONE$)
is a normal subgroup of $H \bar{\wr}K$ (respectively $H \wr K$, 
called the {\em base group}, which we denote by $B$.
\qed\end{definition}

The next result is well known.
It is stated without proof in Silcock \cite{S77} after Lemma 4.

\begin{lemma}
\label{L:wreath_normal}
If $H \neq \ONE$ then every nontrivial normal subgroup of the wreath product $H \wr K$
intersects the base group $B$ nontrivially. 
\end{lemma}
\begin{proof}
We give the proof outlined by Derek Holt on Stack Exchange \cite{H17}. 
Let $\ONE \neq N \lhd H \wr K$ and suppose, for a contradiction,
that $N \cap B = \ONE$. Then $N$ centralises $B$. But
the centraliser of $B$ is contained in $B$ since elements not in $B$
permute the direct factors nontrivially by conjugation. Thus $N \subseteq B$
so $N \cap B \supsetneq \ONE$.
\end{proof}

\begin{example}\em
\label{ex:semiQN_notN}

Let $S$ be a non-abelian simple group and let $A$ be an
abelian group that is not finitely generated. For example, we could take
$S = \A_5, A = C_{p^\infty}$, or make $A$ a free abelian group of infinite rank.
Define $G = S \wr A$. We claim that $G$ is semisimple quasi-Noetherian,
but not Noetherian.

Clearly $G$ is not Noetherian, since the quotient $A$ is not Noetherian.

The main point is that if $N$ is a nontrivial normal subgroup of $G$
then $N \supseteq B$. By Lemma~\ref{L:wreath_normal} we have $N \cap B \neq \ONE$.
So let $(\phi, 1) \in N \cap B$, where $1 \neq \phi \in S^A$. There exists some $a \in A$
such that $g = \phi(a) \neq 1$. Let $\psi \in S^A$ be defined by
\[
\left\{\begin{array}{rcl}
\psi(a) = h & \mbox{where}& [g,h] \neq 1 \\
\psi(b) = 1 &\mbox{if} & b \neq a
\end{array}\right.
\] 
Then the commutator $\xi = [\phi,\psi] \in N$ and takes the value $[g,h] \neq 1$
at $a$ and value $1$ everywhere else in $S$.

Since $S$ is simple, the normal closure of $\xi$ is the
direct factor of $B$ at position $a$, isomorphic to $S$. Hence $N$ contains
every such direct factor, so $S \supseteq B$.

To prove that $G$ is quasi-Noetherian, consider an ascending chain
of normal subgroups
\[
\ONE \neq N_1 \subseteq N_2 \subseteq N_3 \cdots \subseteq G
\]
Then every $N_i \supseteq B$, so we obtain an ascending chain
\[
B/B \subseteq N_1/B \subseteq N_2/B \subseteq N_3 \cdots \subseteq G/B \cong A
\]
which is abelian. Now, modulo $B$, we have $[G, N_i] \subseteq B$
for all $i$, so $G \in \qn$.

Finally, we observe that $G$ is semisimple. Suppose that $X$ is an abelian
normal subgroup of $G$. If $X \neq \ONE$ then $Y = X \cap B \neq \ONE$,
so $B$ has a nontrivial abelian normal subgroup $Y$. But $B$ is a direct product
of non-abelian simple groups. The group $Y$ must intersect each direct factor trivially,
hence it must centralise each direct factor. Therefore $Y = \ONE$, a contradiction.
\qed\end{example}
\begin{remarks}\em
{\rm (a)}
If we take $S$ to be a finite simple group and $A$ to be periodic, then $G$ is locally finite
by $\EEE$-closure of $\LLL\fF$.

\noindent
{\rm (b)}
A similar example, replacing $C_{p^\infty}$ by $\Z^+$, gives
a semisimple quasi-Artinian group that is not Artinian.

\noindent
{\rm (c)}
Replacing $C_{p^\infty}$ by an infinite direct sum of copies of $\Z_p^+$
we obtain a semisimple locally finite group that is both quasi-Artinian and
quasi-Noetherian, but neither Artinian nor Noetherian.

\noindent
{\rm (d)}
Numerous variations on this construction are possible. In particular it is
enough to make $A$ soluble to retain the quasi-Artinian and
quasi-Noetherian properties.
\END\end{remarks}

In general, the same method of proof yields:

\begin{theorem}
\label{T:semi_nonN}
Let $S$ be a non-abelian simple group, let $T$ be a soluble
group, and set $W = S \wr T$. Let $\Delta$ be any of the relations
$\lhd, \lhd^n, \mathrm{sn}, \mathrm{asc}$.

Let $\fX$ be any of the classes
$\max\!\mbox{-}\Delta$, $\min\!\mbox{-}\Delta$.
 Then $W \in \fX$ if and only if $T\in \fX$.
 
Let $\fX$ be either of the classes
$\mathrm{q}\max\!\mbox{-}\lhd$ $\mathrm{q}\min\!\mbox{-}\lhd$.
Then $W \in \fX$.
\qed\end{theorem}

\section{{\em FC}-Groups}
\label{S:FC}

An {\em FC-group} is a group in which every conjugacy class is finite.
Such groups were introduced by Baer \cite{B48}.
Scott \cite[Section 15.1]{S64} presents basic results about {\em FC}-groups.
In this section we study quasi-Noetherian and quasi-Artinian {\em FC}-groups.

In particular we show that for {\em FC}-groups $G$, the
following properties are equivalent:

{\rm (1)} $G$ is quasi-Noetherian.

{\rm (2)} $G$ is quasi-Artinian.

{\rm (3)} $G$ is soluble-by-finite.

{\rm (4)} $G$ is finite-by-soluble.

The next lemma is well known and goes back to Baer:
\begin{lemma}
\label{L:perFCscott}
The following properties of a group $G$ are equivalent:

{\rm (a)} $G$ is a periodic $FC$-group.

{\rm (b)} $G$ is locally normal; that is, 
every finite subset is contained in a finite normal subgroup.

{\rm (c)} Every element of $G$ is contained in a finite normal subgroup
of $G$.

{\rm (d)}
$G$ is generated by finite normal subgroups.
\end{lemma}
\begin{proof} That (a) $\Rightarrow$ (b) is proved in \cite[Section 15.1.12]{S64}.
The rest is trivial.
\end{proof}

Let $\rho_{\LLL\EEE\fA}(G)$ be the {\em locally soluble radical} of $G$,
which is the product of all locally soluble normal subgroups. Philip Hall
gave an unpublished example to show that in general this need not be locally soluble;
it was later published in Robinson \cite[Theorem 8.19]{R72b}.
However, $\rho_{\LLL\EEE\fA}(G)$ is easily seen to be locally soluble for
$FC$-groups. Indeed, more is true:

\begin{lemma}
\label{L:FCrho}
Let $G$ be a periodic FC-group. Then $\rho_{\LLL\EEE\fA}(G) = \sigma(G)$.
\end{lemma}
\begin{proof}
By definition $\sigma(G) \subseteq \rho_{\LLL\EEE\fA}(G)$. For the converse
suppose that $x \in \rho_{\LLL\EEE\fA}(G)$. Then there exists a finite normal subgroup 
$N \lhd G$ such that $x\in N$. Then $x \in N \cap \rho_{\LLL\EEE\fA}(G)$, which
is a soluble normal subgroup of $G$. Hence $x \in \sigma(G)$, so
$\rho_{\LLL\EEE\fA}(G) \subseteq \sigma(G)$.
\end{proof}

We make use of the socle ${\rm soc}(G)$. By Lemma \ref{L:socle},
${\rm soc}(G) = {\rm Dr}_{\lambda \in A} M_\lambda$,
where the $M_{\lambda}$ are minimal normal subgroups of $G$ and $A$ is an index set.
If $G$ is semisimple, the $M_{\lambda}$ are all minimal normal subgroups of $G$,
and the direct decomposition is unique. 
Henceforth, a {\em direct factor} of $ {\rm Dr}_{\lambda \in A} M_\lambda$ is any
product $ {\rm Dr}_{\lambda \in B} M_\lambda$ over some subset $B$ of $A$.

\begin{proposition}
\label{T:LF6}
The socle of a semisimple periodic FC-group is the direct product
of non-abelian finite simple groups.
\end{proposition}
\begin{proof} 
By Lemma \ref{L:socle}(c), ${\rm soc}(G)$ is a direct product of
all minimal normal subgroups.  The minimal normal subgroups are 
finite, semisimple, and obviously must be characteristically simple.
But a characteristically simple finite group is a direct product of
isomorphic simple groups. See Scott \cite[Theorem 7.4.12]{S64}.
Thus ${\rm soc}(G)$ is a direct product
of non-abelian finite simple groups.
\end{proof}

However, the socle need not equal $G$, even when $G$ is finite semisimple. 
The simplest example is $G = \ES_3$, whose socle is $\A_3$.
Also, it is easy to see that $\sigma(G)$ need not be soluble, even when
$G$ is an $FC$-group.

We can strengthen Proposition \ref{T:LF6} as follows. The result is well known,
see for example Tompkinson \cite{T84}, a standard reference for $FC$-groups. 

\begin{proposition}
\label{T:LF6a}
The socle of a semisimple periodic FC-group $G$ is the direct product
of finite normal subgroups of $G$, each of which is a direct product of
finitely many isomorphic copies of some non-abelian finite simple group.
\end{proposition}
\begin{proof}
For each isomorphism type $\mathcal{S}$ of finite simple groups,
let ${\rm soc}_\mathcal{S}(G)$ be the subgroup of ${\rm soc}(G)$
generated by all direct factors of isomorphism type $\mathcal{S}$.
Then ${\rm soc}(G) = {\rm Dr}_\mathcal{S}\ {\rm soc}_\mathcal{S}(G)$.
Each subgroup ${\rm soc}_\mathcal{S}(G)$ is characteristic in 
${\rm soc}(G)$, hence normal in $G$.

Let $S$ be a simple direct factor of ${\rm soc}_\mathcal{S}(G)$.
Its normal closure $\langle S\rangle^G$ is contained in a finite normal
subgroup of $G$, and also in ${\rm soc}(G)$. It is generated by
finitely many conjugates of $S$. By Lemma \ref{L:socle}(b) it is a direct
factor of ${\rm soc}_\mathcal{S}(G)$. Its centraliser in
${\rm soc}_\mathcal{S}(G)$ is the complementary direct factor.
Inductively, we can split ${\rm soc}_\mathcal{S}(G)$ as a direct product
of finite normal subgroups of $G$, each being a direct factor
of ${\rm soc}_\mathcal{S}(G)$.
\end{proof}

\begin{theorem}
\label{C:FCsoc}
$ $

{\rm (a)} Let $G$ be a quasi-Noetherian 
semisimple periodic FC-group. Then $G$ is finite.

{\rm (b)} Let $G$ be a quasi-Artinian 
semisimple periodic FC-group. Then $G$ is finite.
\end{theorem}
\begin{proof}

(a) {\em Quasi-Noetherian case}. We first prove that ${\rm soc}(G)$ is finite.
For a contradiction, assume that ${\rm soc}(G)$ is infinite. Then
there exist countably many distinct finite normal subgroups $S_i$ of $G$ such that
each $S_i$ is a direct factor of ${\rm soc}(G)$.  Let
\[
N_i =  \prod_{n=1}^i S_n \cong S_1 \times S_2 \times \cdots \times S_i
\]
so that $N_1 \subseteq N_2 \subseteq \cdots$.

Since $G \in \qn$, there exists $m$ such that
\[
[G^{(m)}, N_\infty] \subseteq N_m 
\]
Since $G$ is semisimple, ${\rm soc}(G)$ is perfect, so
${\rm soc}(G) \subseteq G^{(m)}$. Therefore $[{\rm soc}(G),N_k] \subseteq N_m$
for all $k \geq 1$. But 
 $[{\rm soc}(G),N_{m+1}] = N_{m+1} \not \subseteq N_m$, a contradiction.
 Therefore ${\rm soc}(G)$ is finite.
 
 We can now show that $G$ is finite. Let $S = {\rm soc}(G)$ and $C = C_G(S)$.
 Then $C \lhd G$ and $C$ has finite index in $G$. Moreover, $S \cap C = \zeta_1(S)=\ONE$
 by semisimplicity. 
 Suppose that $C > \ONE$. Let $1 \neq x \in  C$. Since $G$ is a periodic $FC$-group,
 the normal closure $N= \langle x \rangle^G$ is finite, nontrivial, and contained in $C$. 
 Therefore $N$ contains a minimal
 normal subgroup $M$ of $G$, so $M \subseteq S$ by definition of the socle.
 This contradicts $S \cap C = \ONE$. Therefore $C=\ONE$. But $C$
 has finite index in $G$, so $G$ is finite.
 
 (b) {\em Quasi-Artinan case}. The proof is similar to (a). 
 Again we first prove that ${\rm soc}(G)$ is finite.
For a contradiction, assume that ${\rm soc}(G)$ is infinite. Then
there exist countably many distinct nontrivial finite normal subgroups $S_i$ of $G$ such that
each $S_i$ is a direct factor of ${\rm soc}(G)$.  Let
\[
N_i = \prod_{n=i}^\infty S_n \cong  S_i \times S_{i+1} \times \cdots 
\]
so that $N_1 \supseteq N_2 \supseteq \cdots$ and $N_\infty =\ONE$.

Since $G$ is quasi-Artinian, there exists $m$ such that $[G^{(m)},N_m] \subseteq N_\infty$.
But $N_m \subseteq {\rm soc}(G)$, and when $G$ is semisimple ${\rm soc}(G)$ is perfect,
so ${\rm soc}(G) \subseteq G^{(m)}$. Therefore $S_m \subseteq N_m \subseteq G^{(m)}$,
so $S_m \subseteq [N_m,N_m] \subseteq N_\infty = \ONE$. Thus $S_m$ is abelian,
contradicting $G$ being semisimple.
\end{proof}

\begin{corollary}
\label{P:perFCqN}
Let $G$ be a periodic FC-group. If either $G \in \qn$ or
$G \in \qa$, then $G/\rho_{\LLL\EEE\fA}(G)$ is finite (and semisimple),
hence a direct product of finitely many non-abelian finite simple groups.
\end{corollary}
\begin{proof}
By Lemma \ref{L:FCrho}, the group $\rho_{\LLL\EEE\fA}(G)$ is equal to $\sigma(G)$
so $S = G/\rho_{\LLL\EEE\fA}(G)$ is semisimple.
Since both $\qn$ and $\qa$ are $\QQQ$-closed, $S \in \qn$ or $S \in \qa$.
By Theorem \ref{T:LF6a}, $S$ is a direct product
of finitely many non-abelian finite simple groups.
\end{proof}

In Theorem \ref{C:FCsoc} the condition of semisimplicity cannot be
omitted, because any infinite periodic abelian group is
quasi-Noetherian, quasi-Artinian, and an $FC$-group.

We will make use of the following simple results on central extensions.

 \begin{proposition}
\label{P:scott15.1.16}
If $G$ is an FC-group, then $G/\zeta_1(G)$ is locally normal.
\end{proposition}
\begin{proof}
See Scott \cite[15.1.16]{S64}.
\end{proof}

Clearly $\zeta_1(G) \subseteq \sigma(G)$. So 
$G/\sigma(G)$ is locally normal, that is, periodic {\em FC}.
Another immediate consequence is:

\begin{corollary}
\label{C:FC-centre}
The soluble radical $\sigma(G)$ of an FC-group
is a periodic extension of the centre $\zeta_1(G)$.
\qed\end{corollary}

\begin{theorem}
\label{T:FCmain}
Let $G$ be an FC-group. Then the following properties are equivalent:

{\rm (a)} $G$ is quasi-Noetherian.

{\rm (b)} $G$ is quasi-Artinian.

{\rm (c)} $G$ is soluble-by-finite.

{\rm (d)} $G$ is finite-by-soluble.

{\rm (e)} $\sigma(G)$ is soluble and $G/\sigma(G)$ is finite.

%{\rm (f)} $G/\zeta_1(G)$ is finite.

%{\rm (g)} $G'$ has finite index in $G$.
\end{theorem}

In this theorem we do not assume $G$ is periodic.
However, Theorem \ref{T:FCmain} reduces to the periodic case,
by virtue of the next two lemmas. The resulting proof is given below.

\begin{lemma}
\label{L:FCZ}
If $G$ is an FC-group then $G/\zeta_1(G)$ is a periodic FC-group.
\end{lemma}
\begin{proof}
See Scott \cite[]{S64}.
\end{proof}

\begin{lemma}
\label{L:FCmodZ}
Properties {\rm (a)--(e)} hold for $G$ if and only if they hold for
$G/\zeta_1(G)$.
\end{lemma}
\begin{proof}
{\rm (a)} This is Proposition \ref{P:qNZ}.

{\rm (b)} This is Proposition \ref{P:qAZ}.

{\rm (c)} Obvious.

{\rm (d)} $G$ is finite-by-soluble if and only if $G'$ has finite index
in $G$.

Let $Z = \zeta_1(G)$.
Clearly if $G$ is finite-by-soluble then $G/Z$ is finite-by-soluble.

For the converse, suppose that $G/Z$ is finite-by-soluble.
Then there is a normal subgroup $N \lhd G$ such that
$N/Z$ is finite and $G/N$ is soluble. Therefore
$N/\zeta_1(N)$ is soluble.
Neumann \cite[Theorem 5.3]{N51} proves that for any group $G$,
if $G/\zeta_1(G)$ is finite then $G'$ is finite. Therefore $N'$ is finite.
Now $G/N'$ is soluble by $\EEE$-closure, so $G$ is finite-by-soluble.

{\rm (e)} Obvious.
\end{proof}

\begin{proof}[Proof of Theorem \ref{T:FCmain}]

By Lemmas  \ref{L:FCZ} and \ref{L:FCmodZ} we may assume that $G$ is 
a periodic $FC$-group. By Lemma \ref{L:perFCscott}(b), $G$ is locally normal.
The following implications hold for the quasi-Noetherian case:

(a) $\Rightarrow$ (c): Let $G$ be quasi-Noetherian. By Theorem \ref{T:solrad}, $\sigma(G)$
is soluble, so $G/\sigma(G)$ is semisimple. Theorem \ref{C:FCsoc}(a) now implies that
$G/\sigma(G)$ is finite. 

(c) $\Rightarrow$ (d): There is a soluble subgroup $S \lhd G$ such that $G/S$ is finite.
Therefore finitely many elements $x_1, \ldots, x_k$ generate $G$ modulo $S$. The group
$F = \langle x_1, \ldots, x_k \rangle^G$ is finite, and $G=SF$. Therefore $G/F$ is
soluble.

(d) $\Rightarrow$ (a): This follows from Corollary \ref{C:qNbyF2}
since every soluble group is quasi-Noetherian.

(d) $\Leftrightarrow$ (e): Obvious.

Finally we deal with the quasi-Artinian case. 

(b) $\Leftrightarrow$ (c): 
McLain \cite{M59} shows that locally soluble
groups with $\min-\lhd$ need not be soluble, so locally soluble quasi-Artinian
groups need not be soluble. So the proof has to use the $FC$ property.

Let $G$ be a quasi-Artinian $FC$-group. 
Proposition \ref{P:scott15.1.16} states that $G/\zeta_1(G)$ is
locally normal. Theorem \ref{C:FCsoc}(b) implies that
$G/\zeta_1(G)$ is finite. Thus the
locally soluble radical of $G$ is equal to its soluble radical $\sigma(G)$,
and this is soluble. So $G$ is soluble-by-finite, property (c).

Conversely, (c) $\Rightarrow$ (d), so $G$ is finite-by-soluble.
By Sakamoto \cite[Lemma 2.1]{S85}(a), $G$ is quasi-Artinian, property (b).
\end{proof}

\ignore{%%%%%%%%%%%%%%%%%%%%%
We can add detail in the periodic case:

\begin{theorem}
\label{T:FCmainper}
Let $G$ be a periodic FC-group. Then the following properties are equivalent:

{\rm (a)} $G$ is quasi-Noetherian.

{\rm (b)} $G$ is quasi-Artinian.

{\rm (c)} $G/\zeta_1(G)$ is finite.

{\rm (d)} $G'$ has finite index in $G$.
\end{theorem}
\begin{proof}
Theorem \ref{T:FCmain} proves that (a) $\Leftrightarrow$ (b). 
\RED{Theorem \ref{C:FCsoc}(b) implies that $G/\zeta_1(G)$ is finite},
so (b) $\Rightarrow$ (c). Neumann \cite[Theorem 5.3]{N51} shows that
(c) $\Rightarrow$ (d). Finally, (d) $\Rightarrow$ (a) by Theorem \ref{T:FCmain}(d).
\end{proof}

\RED{
 Conditions (c) or (d) imply (a) and (b) without assuming periodicity. 
 
However, the equivalence of
condition (c) to either (a) or (b) 
is false for non-periodic $FC$-groups.
 If $G$ is soluble but 
 $G/\zeta_1(G)$ is infinite then $G$ satisfies (a) and (b) but not (c).
The equivalence of condition (d) to either (a) or (b) 
is also false for non-periodic $FC$-groups, since
any abelian group is $FC$ and an infinite abelian group (such as $\Z$) 
does not satisfy (d).
}
}%%%%%%%%%%%%%%%%%%%%%%%

\end{document}